\documentclass[11pt,a4paper]{amsart}
\usepackage[T1]{fontenc}
\usepackage{lmodern}
\usepackage{amsmath,amssymb,amsthm,mathrsfs,mathtools}
\usepackage[a4paper,margin=1in]{geometry}
\usepackage{microtype,enumitem,cite}
\usepackage{xcolor}
\usepackage[colorlinks=true,linkcolor=blue,citecolor=blue,urlcolor=blue]{hyperref}
\numberwithin{equation}{section}
\newtheorem{theorem}{Theorem}[section]
\newtheorem{proposition}[theorem]{Proposition}
\newtheorem{lemma}[theorem]{Lemma}
\newtheorem{corollary}[theorem]{Corollary}
\theoremstyle{remark}
\newtheorem{remark}[theorem]{Remark}
\newcommand{\R}{\mathbb R}

\newcommand{\norm}[1]{\left\|#1\right\|}
\newcommand{\dd}{\,\mathrm d}
\allowdisplaybreaks[4]
\title[Global stability for Boussinesq with vertical dissipation]{Global stability of the 2D Boussinesq system with vertical viscosity and vertical thermal diffusion}
\author[L. Du]{Lili Du}
	\address{Department of Mathematics, Sichuan University, Chengdu 610065, PR China}
	\email{{dulili@scu.edu.cn}}
\author[M. Wan]{Mengru Wan*}
\address{Department of Mathematics, Sichuan University, Chengdu 610065, PR China}
\email{{wanmengru@stu.scu.edu.cn}}
\thanks{$^*$ Corresponding author.}
\date{}

\begin{document}
\begin{abstract}
In this paper, we establish global $H^2$ stability for the 2D Boussinesq system with vertical viscosity and vertical thermal diffusion near the hydrostatic equilibrium on the whole space.
The main difficulty is to close the second-order energy estimate in the absence of horizontal dissipation.
The energy estimate for the horizontal second derivatives
contains nonlinear terms that cannot be directly
absorbed by the vertical dissipation.

To close this second-order energy estimate, the key idea is to split the first-derivative factors
in the nonlinear terms into low and high vertical
frequencies.
The nonlinear terms containing high-frequency factors
are controlled by the vertical dissipation using anisotropic estimates.
For the low-frequency terms, we exploit the
velocity--temperature coupling to construct a cubic
energy correction whose time derivative cancels
the difficult nonlinear terms.
Further cancellations and commutator estimates
control the remainder, closing the uniform-in-time
$H^2$ energy estimate for sufficiently small perturbations.
\end{abstract}
\maketitle
\enlargethispage{5pt}
\tableofcontents
\section{Introduction}\label{sec:introduction}
\subsection{Model and motivation}
The Boussinesq system describes buoyancy-driven incompressible
flows and is widely used to model large-scale atmospheric
and oceanic motion, including cold fronts and jet streams,
as well as Rayleigh--B\'enard convection \cite{CaoWu2013,BenSaidPandeyWu2022,Pedlosky1987,Vallis2017,SpiegelVeronis1960}.
The system couples fluid motion with heat transport:
temperature-induced density variations give rise to buoyancy
forces, while the velocity field transports temperature
through advection.
Beyond its physical significance, the 2D inviscid Boussinesq system
also bears a close structural relation to the
3D axisymmetric Euler equations
with swirl \cite{CaoWu2013, MajdaBertozzi2002}. Owing to its physical significance and inherent mathematical challenges, the Boussinesq system has attracted considerable attention.

The general 2D anisotropic Boussinesq system can be written as follows
\begin{equation}\label{eq:original}
\begin{cases}
 \partial_t U+U\cdot\nabla U
     +\nabla P
   =\nu_1\partial_1^2U+\nu_2\partial_2^2U+\Theta e_2,\\
 \partial_t\Theta+U\cdot\nabla\Theta
   =\kappa_1\partial_1^2\Theta+\kappa_2\partial_2^2\Theta,\\
 \nabla\cdot U=0,
\end{cases}
\qquad x\in\R^2,\quad t>0,
\end{equation}
where $U=(U_1,U_2)$, $P$, and $\Theta$ denote the velocity, pressure, and temperature, respectively, and $e_2=(0,1)$. For notational convenience, we write
$\partial_i=\frac{\partial}{\partial x_i}$ and
$\partial_i^2=\frac{\partial^2}{\partial x_i^2}$,
$i=1,2$. The nonnegative constants $\nu_i$ and $\kappa_i$ are the viscosity and thermal diffusivity in the corresponding directions. These coefficients may differ between the horizontal and vertical directions, allowing the model to describe anisotropic dissipation in geophysical flows~\cite{CheminEtAl2000,CheminEtAl2006,MiaoZheng2014}. Taking \(\nu_1,\nu_2>0\) and \(\kappa_1,\kappa_2>0\) yields the system with full viscosity and thermal diffusion.
If instead some of these coefficients vanish while the others
remain positive, we obtain a system with partial dissipation. In certain strongly stratified decaying flows, vertical
shear can dominate kinetic energy dissipation
\cite{MajdaGrote1997}.
Boussinesq models with only vertical viscosity and vertical
thermal diffusion provide an idealized framework for
studying vertical momentum and heat diffusion in the
absence of horizontal diffusion \cite{DengWuZhang2021}.

In this paper, we investigate global stability for system \eqref{eq:original} with
$\nu_1=\kappa_1=0, \nu_2=\nu>0, \kappa_2=\kappa>0$ near the hydrostatic equilibrium
\[
 U^{\mathrm{(0)}}=0,\qquad \Theta^{\mathrm{(0)}}=x_2,
 \qquad P^{\mathrm{(0)}}=\frac{1}{2}x_2^2.
\]
Introducing the perturbation variables
\[
 u\coloneqq U,\qquad
 \theta\coloneqq\Theta-\Theta^{\mathrm{(0)}},\qquad
 p\coloneqq P-P^{\mathrm{(0)}},
\]
yields
\begin{equation}\label{eq:system}
\begin{cases}
 \partial_t u+u\cdot\nabla u+\nabla p
       =\nu\partial_2^2u+\theta e_2,\\
 \partial_t\theta+u\cdot\nabla\theta+u_2
       =\kappa\partial_2^2\theta,\\
 \nabla\cdot u=0,\\
 (u,\theta)|_{t=0}=(u_0,\theta_0).
\end{cases}
\end{equation}
The motivation for our study comes from the recent work of Kang, Lee and Nguyen \cite[Remark~1.2(3),Case~C]{KangLeeNguyen2024}, who investigated global stability for the
2D Boussinesq system with partial dissipation, and noted that stability and
large-time behavior under only vertical viscosity and thermal diffusion had not yet
been investigated. The stability problem was also explicitly identified as
open in \cite[p.~102]{LinEtAl2025}, where the authors
stated that\footnote{Reference [33] in the quotation corresponds to
Cao and Wu \cite{CaoWu2013} in the present bibliography.}
\begin{quote}
\itshape
``Cao and Wu [33] established the global-in-time existence of
classical solutions to the 2D anisotropic Boussinesq equations
with vertical dissipation in $\mathbb R^2$ and solved the global
regularity problem. The stability of the 2D Boussinesq equations
with only horizontal or vertical dissipation remains an open problem.''
\end{quote}

In this paper, we resolve this open problem for system~\eqref{eq:system} with vertical viscosity and vertical thermal diffusion by establishing global stability
near the hydrostatic equilibrium for sufficiently small initial perturbations in $H^2(\mathbb R^2)$.
\subsection{Related results}
To place our study in context, we briefly review related results on the existence of solutions and
stability to the 2D Boussinesq system.
The classical global existence theory for the Boussinesq system
with full viscosity and thermal diffusion dates back to Cannon and DiBenedetto
\cite{CannonDiBenedetto1980}. When full viscosity is retained but thermal diffusion
is absent, global existence still holds, as proved
in \cite{HouLi2005,Chae2006}.
The complementary case of full thermal diffusion
without viscosity was also treated in \cite{Chae2006}.
Further results for less regular initial data can be found in
\cite{DanchinPaicu2009,ZhouLi2017}.
For partial dissipation, global well-posedness
was established for the two mixed configurations in
\cite{ChenLiu2017} and for vertical viscosity and vertical
thermal diffusion in \cite{CaoWu2013}, which was later extended to less regular initial data in  \cite{LiTiti2016}. Further global existence results with partial dissipation can be found in
\cite{DanchinPaicu2011,LariosLunasinTiti2013,AdhikariEtAl2016}, and a broader survey encompassing partial and fractional dissipation is provided in \cite{Wu2016Survey}
and the references therein.

It is well known that global existence alone does not guarantee that small perturbations of a steady state remain bounded for all time.
The corresponding stability problem depends on both
the background state and the dissipation.
We focus below on global stability under various dissipative mechanisms.

\medskip
\noindent\textbf{Full viscosity or full thermal diffusion.}
Stability near hydrostatic equilibria has been studied
for systems in which dissipation acts in only one
of the two equations.
For the system with full viscosity and no thermal
diffusion, Doering, Wu, Zhao and Zheng
\cite{DoeringEtAl2018} investigated the long-time
behavior of large perturbations on a class of bounded
domains under stress-free boundary conditions.
In the periodic setting $\mathbb T^2$,
\cite{TaoEtAl2020} established linear asymptotics
and nonlinear stability, with further stratification
and quantitative decay results under additional
assumptions.
Stability is also possible when diffusion acts only
in the temperature equation.
For full thermal diffusion and no viscosity,
Kang, Lee and Nguyen
\cite[Remark~1.2(3)]{KangLeeNguyen2024}
observed that their argument also yields global
$H^1$ or $H^2$ stability on $\mathbb R^2$
for sufficiently small initial perturbations.

\medskip
\noindent\textbf{Directional partial dissipation.}
When viscosity is restricted to a single spatial
direction, the form of thermal dissipation and its
interaction with the velocity become central
to the stability analysis.
For vertical viscosity and thermal damping,
\cite{LaiWuZhong2021} established global $H^2$ stability
near hydrostatic equilibrium on $\mathbb R^2$
for sufficiently small initial perturbations.
Building on this stability result,
\cite{LaiWuXuZhangZhong2021} obtained algebraic
$L^2$ decay estimates for the solution and several
spatial derivatives under smallness assumptions
in $H^2(\mathbb R^2)\cap L^1(\mathbb R^2)$.

Stability also holds when thermal damping is replaced by diffusion
in a single direction.
For vertical viscosity and horizontal thermal
diffusion, \cite{BenSaidPandeyWu2022} established
global $H^2$ stability on $\mathbb R^2$
for sufficiently small initial perturbations.
The initial regularity requirement was subsequently
lowered to $H^1$ in \cite{ZhouWu2026}.
For the complementary configuration with horizontal
viscosity and vertical thermal diffusion,
\cite{AdhikariEtAl2022} proved global $H^2$ stability
for sufficiently small initial perturbations on
$\mathbb T\times\mathbb R$. To the best of our knowledge, the corresponding global \(H^2\) stability problem near hydrostatic equilibrium in the whole space \(\mathbb R^2\) remains unresolved. Further dissipation cases, in which the two velocity components have different viscosity operators, were treated in
\cite{JiLiWeiWu2019,KangLeeNguyen2024}.

When viscosity and thermal diffusion act in the same
direction, both equations lack direct diffusive
control in the other direction.
For horizontal viscosity and horizontal thermal
diffusion, the available results also illustrate
the role of the spatial domain.
On $\mathbb T\times\mathbb R$,
\cite{DongEtAl2021} established global $H^2$ stability
near hydrostatic equilibrium for sufficiently small
initial perturbations.
The argument uses the Poincar\'e inequality
for horizontal oscillations provided by
the periodic geometry. However, in the whole space $\mathbb{R}^2$, the corresponding
Poincar\'{e} inequality is unavailable, making the energy estimates
more difficult to close.  To overcome this difficulty,
\cite{WuYanZhu2026} combined horizontal dissipation with the dispersive effects
of internal gravity waves and established global existence
and anisotropic decay for sufficiently small initial perturbations
in $H^k(\mathbb{R}^2)\cap W^{3,1}(\mathbb{R}^2)$, with $k\ge14$.

For system~\eqref{eq:original} with
$\nu_1=\kappa_1=0$ and $\nu_2,\kappa_2>0$,
the pioneering work of Cao and Wu \cite{CaoWu2013}
 established
global existence and uniqueness for arbitrary
$H^2(\mathbb R^2)$ initial data. This global existence result does not directly apply to
the perturbation system~\eqref{eq:system}, since the total
initial temperature $\Theta_0=x_2+\theta_0$ does not belong
to $H^2(\mathbb R^2)$ even when
$\theta_0\in H^2(\mathbb R^2)$.
Moreover, global existence alone does not imply stability
near a nontrivial steady state. Such stability requires
uniform-in-time control of the perturbations in terms
of the initial data. The stability analysis for the
system with vertical viscosity and vertical thermal
diffusion depends on the structure of the background state.
For the Couette flow $U=(x_2,0)$, $\Theta=0$, linear stability on
$\mathbb T\times\mathbb R_+$ was studied in
\cite{TaoWu2019}.
Turning to the nonlinear problem, Deng, Wu and Zhang
\cite{DengWuZhang2021} established stability on
$\mathbb T\times\mathbb R$
under viscosity-dependent smallness conditions
on the initial perturbations.
Their argument exploits enhanced dissipation
induced by the interaction between the background
shear and vertical diffusion. Zhang and Zi \cite{ZhangZi2023} subsequently improved
the viscosity-dependent stability thresholds
under stronger Sobolev regularity assumptions
on the initial perturbations.

For the hydrostatic equilibrium $U=0$, $\Theta=x_2$, the background velocity vanishes,
so the shear-induced enhanced dissipation used in the Couette
analysis is unavailable. Instead, the vertical background
temperature gradient introduces a linear coupling between the
vertical velocity and the temperature perturbation, requiring
a different approach to stability.
For the Boussinesq system on $\mathbb R^2$ with only vertical
viscosity and vertical thermal diffusion, Kang, Lee and Nguyen
\cite[Remark~1.2(3), Case~C]{KangLeeNguyen2024} noted that stability and large-time
behavior near this equilibrium had not yet been investigated.
In addition, the corresponding stability problem was described as
open in \cite[p.~102]{LinEtAl2025}.

The purpose of this paper is to establish global
$H^2$ stability for the system \eqref{eq:system} near this hydrostatic equilibrium
for sufficiently small initial perturbations.
The stability estimate is uniform in time and requires
no additional spatial integrability or symmetry
assumptions.
The main result is stated below, and the proof strategy
is presented in Subsection~\ref{sec:strategy}.

\subsection{Main result}
From now on, we consider \eqref{eq:system} in the whole
space $\mathbb R^2$.
Unless otherwise specified, $L^p$
and $H^s$ denote $L^p(\mathbb R^2)$ and
$H^s(\mathbb R^2)$, respectively. Set
\[
\|(u,\theta)\|_{H^2}^2
:=\|u\|_{H^2}^2+\|\theta\|_{H^2}^2.
\]
The same convention applies to tuples in other norms.
Our main result is as follows.
\begin{theorem}[Global stability]\label{thm:main}
Let \(\nu, \kappa > 0\). Assume \((u_0, \theta_0) \in H^2(\mathbb{R}^2)\) with \(\nabla \cdot u_0 = 0\). There exists a sufficiently small constant \(\varepsilon_0 > 0\) such that, if
\[
 \| (u_0, \theta_0) \|_{H^2} \le \varepsilon_0,
\]
then system \eqref{eq:system} admits a unique global solution \((u, \theta) \in C([0, \infty); H^2(\mathbb{R}^2))\) satisfying
\begin{equation}\label{eq:result}
 \sup_{t\ge0}\norm{(u,\theta)(t)}_{H^2}^2
 +\int_0^\infty\norm{\partial_2(u,\theta)(t)}_{H^2}^2\dd t
 \le C\varepsilon_0^2.
\end{equation}
where \(C > 0\) is a constant depending only on \(\nu\) and \(\kappa\), independent of \(\varepsilon_0\) and \(t\).
\end{theorem}

\begin{remark}
Theorem~\ref{thm:main} resolves the stability question for system~\eqref{eq:system} with vertical viscosity and thermal diffusion, thereby resolving Case C proposed in \cite[Remark 1.2(3)]{KangLeeNguyen2024}. Notably, the smallness assumption is required only in \(H^2(\mathbb{R}^2)\), and no additional \(L^1\) integrability, spatial moment conditions, or symmetry assumptions are needed. In particular, $\partial_1^2u$ and $\partial_1^2\theta$
remain uniformly bounded in $L^2$ for all time,
although dissipation acts only in the vertical direction.
\end{remark}
\begin{remark}
The vertical viscosity coefficients in the two velocity
equations need not be equal.
Theorem~\ref{thm:main} remains valid when
$\nu\partial_2^2u$ is replaced by
\[
\begin{pmatrix}
\nu\partial_2^2u_1\\
\mu\partial_2^2u_2
\end{pmatrix},
\qquad \nu,\mu>0,
\]
with the velocity dissipation in the energy estimate
replaced by
\[
\nu\|\partial_2u_1\|_{H^2}^2
+\mu\|\partial_2u_2\|_{H^2}^2.
\]
The smallness threshold and the constant in the estimate
depend on $\nu$, $\mu$, and $\kappa$.
\end{remark}
\begin{remark}
The stability problem considered here cannot be reduced, by a coordinate interchange alone, to the case with horizontal viscosity and horizontal thermal diffusion. Such an interchange also changes the direction of the buoyancy force and the background temperature gradient.
\end{remark}
As a byproduct of Theorem~\ref{thm:main}, we obtain
global $H^2$ stability for the following system,
which corresponds to the equal-coefficient Case~A in
\cite[Remark~1.2(3)]{KangLeeNguyen2024}:
\begin{equation}\label{eq:caseA}
\left\{
\begin{aligned}
&\partial_t u+u\cdot\nabla u+\nabla p
 =\nu
 \begin{pmatrix}
 \Delta u_1\\
 0
 \end{pmatrix}
 +\theta e_2,\\
&\partial_t\theta+u\cdot\nabla\theta+u_2
 =\kappa\partial_2^2\theta,\\
&\nabla\cdot u=0,\\
&\left.(u,\theta)\right|_{t=0}
 =(u_0,\theta_0),
\end{aligned}
\right.
\qquad x\in\mathbb R^2.
\end{equation}
where $\nu,\kappa>0$.

\begin{corollary}[Global stability]
Let $(u_0,\theta_0)$ satisfy the assumptions of
Theorem~\ref{thm:main}.
Then system~\eqref{eq:caseA} admits a unique global
solution
$
(u,\theta)\in C([0,\infty);H^2(\mathbb R^2))
$
satisfying, for every $t\ge0$,
\begin{equation}\label{eq:case-A-stability}
\begin{aligned}
&\|u(t)\|_{H^2}^2+\|\theta(t)\|_{H^2}^2+\int_0^t
\left(
\nu\|\nabla u_1(s)\|_{H^2}^2
+\kappa\|\partial_2\theta(s)\|_{H^2}^2
\right)\,ds
\le C\varepsilon_0^2,
\end{aligned}
\end{equation}
where $C>0$ depends only on $\nu$ and $\kappa$.
\end{corollary}

\begin{remark}
The divergence-free condition implies
\[
\begin{pmatrix}
\Delta u_1\\
0
\end{pmatrix}
=
\partial_2^2u+\nabla(\partial_1u_1).
\]
Thus, setting $\widetilde p=p-\nu\partial_1u_1$
transforms the velocity equation into
\[
\partial_tu+u\cdot\nabla u+\nabla\widetilde p
=\nu\partial_2^2u+\theta e_2.
\]
The temperature equation remains unchanged.
The conclusion therefore follows from
Theorem~\ref{thm:main}. Moreover, the divergence-free condition gives
\[
\|\nabla u_1\|_{H^2}^2
=\|\partial_2u\|_{H^2}^2,
\]
so the stability estimate follows from
Theorem~\ref{thm:main}.
\end{remark}
\begin{remark}
In \cite[Remark~1.3(3)]{KangLeeNguyen2024}, the authors
state that the equal-coefficient Case~A can be treated
using techniques from earlier works \cite{AdhikariEtAl2022,BenSaidPandeyWu2022}, without providing
the details of this extension.
Here this case follows directly from
Theorem~\ref{thm:main} through the pressure transformation
above.
Our proof of the theorem combines a vertical-frequency
decomposition with a cubic energy correction to close
the uniform-in-time $H^2$ estimate.
\end{remark}
\subsection{Main difficulty and strategy of the proof}\label{sec:strategy}
The proof of global stability relies on the energy method.
The main difficulty is to control the nonlinear terms involving
horizontal second derivatives using only the vertical dissipation.
To illustrate this difficulty, consider
the term
\begin{align}\label{A}
 \int_{\R^2}(\partial_1\theta)(\partial_1^2\theta)(\partial_1\partial_2u_2)\dd x,
\end{align}
which arises in the second-order temperature energy estimate.
A direct application of H\"older's inequality gives
\[
 \left|\int_{\R^2}(\partial_1\theta)(\partial_1^2\theta)(\partial_1\partial_2u_2)\dd x\right|
 \le \norm{\partial_1 \theta }_{L^\infty}
      \norm{\partial_1^2 \theta }_{L^2}\norm{\partial_1\partial_2 u_2 }_{L^2}.
\]
However, the above estimate does not yield the bound
$
C\|(u,\theta)\|_{H^2}
\|(\partial_2u,\partial_2\theta)\|_{H^2}^{2}
$
needed to absorb the nonlinear term into the vertical
dissipation for small perturbations.

To close the $H^2$ energy estimate, we first split the
first-derivative factors in the nonlinear terms
into low and high vertical frequencies. Let $\mathcal P$
be the vertical frequency cutoff operator defined in \eqref{eq:P}.
The second-derivative factors are left unchanged.
For the term \eqref{A}, we write
\begin{align*}
&\int_{\mathbb R^2}
\partial_1\theta\,\partial_1^2\theta\,
\partial_1\partial_2u_2\,dx =
\int_{\mathbb R^2}
\mathcal P(\partial_1\theta)\,\partial_1^2\theta\,
\partial_1\partial_2u_2\,dx
+
\int_{\mathbb R^2}
(I-\mathcal P)(\partial_1\theta)\,\partial_1^2\theta\,
\partial_1\partial_2u_2\,dx,
\end{align*}
where $I$ denotes the identity operator.

For the second integral, since the frequency support of $I-\mathcal P$ is bounded
away from zero in the vertical direction, combining Fourier inversion with the Cauchy--Schwarz
and H\"older inequalities gives
\begin{align*}
\left|
\int_{\mathbb R^2}
(I-\mathcal P)(\partial_1\theta)\,
\partial_1^2\theta\,\partial_1\partial_2u_2\,dx
\right| \le&
\|(I-\mathcal P)(\partial_1\theta)\|_{L^\infty}
\|\partial_1^2\theta\|_{L^2}
\|\partial_1\partial_2u_2\|_{L^2}\\
\le&
C\|(u,\theta)\|_{H^2}
\|\partial_2(u,\theta)\|_{H^2}^2.
\end{align*}

To handle the first integral, the key idea is to construct
a suitable energy correction $Q$ using the coupling
between the vertical velocity and the temperature
in the following equations:
\begin{equation}\label{eq:coupling}
\begin{cases}
\partial_t u_2+u\cdot\nabla u_2
=\theta-\partial_2p+\nu\partial_2^2u_2,\\
\partial_t\theta+u\cdot\nabla\theta
=-u_2+\kappa\partial_2^2\theta.
\end{cases}
\end{equation}
To estimate $Q$, we first use Fourier inversion
and the Cauchy--Schwarz inequality to obtain
\[
\|\mathcal P(\nabla(u,\theta))\|_{L^\infty}
\le C\|(u,\theta)\|_{H^2}.
\]
Each term in $Q$ contains one low-frequency
first-derivative factor and two second-derivative factors.
 H\"older's inequality with $L^\infty$, $L^2$ and $L^2$ gives
\[
|Q|\le C\|(u,\theta)\|_{H^2}^3.
\]
Consequently, the modified energy is equivalent to
the original $H^2$ energy for sufficiently small
perturbations.

Differentiating $Q$ in time and using
\eqref{eq:coupling}, we obtain an exact cancellation
of the difficult low-frequency nonlinear terms
in the modified energy identity.
These terms therefore
need not be estimated separately. It remains to control
the remainder generated by differentiating $Q$.
Using further cancellations, anisotropic estimates,
and commutator bounds, we bound this remainder by
\[
C_{\nu,\kappa}
\bigl(
\|(u,\theta)\|_{H^2}
+\|(u,\theta)\|_{H^2}^2
\bigr)
\|\partial_2(u,\theta)\|_{H^2}^2.
\]
For sufficiently small perturbations, the remainder
is absorbed by the vertical dissipation.
Together with the equivalence of the modified and
original energies, this allows us to close the
uniform-in-time $H^2$ estimate by a continuity argument.

The rest of the paper is organized as follows.
Section~\ref{sec:preliminaries} introduces the notation
and establishes the auxiliary estimates.
In Section~\ref{sec:proof}, we derive the uniform-in-time
$H^2$ estimate and complete the proof of
Theorem~\ref{thm:main}.
\section{Preliminaries}\label{sec:preliminaries}
In this section, we introduce the notation and establish
the auxiliary estimates used in the proof of
Theorem~\ref{thm:main}.
\subsection{Notation and the vertical frequency cutoff operator}

Unless otherwise stated, all spatial integrals and norms
are taken over $\mathbb R^2$.
The $C$ denotes a positive constant that may vary
from line to line. For nonnegative quantities $A$ and $B$, we write $A\asymp B$
if $cB\le A\le CB$ for some constants $c,C>0$
independent of the function and time.
For $1\le p,q<\infty$,
we define the mixed norm by
\[
\|f\|_{L_{x_i}^{p}L_{x_j}^{q}}
:=
\left(
\int_{\mathbb R}
\left(
\int_{\mathbb R}
|f(x_1,x_2)|^{q}\,dx_j
\right)^{\frac{p}{q}}
\,dx_i
\right)^{\frac{1}{p}}, \quad i,j=1,2,
\]
with the corresponding norm replaced by the essential supremum
when $p=\infty$ or $q=\infty$. Thus the norm in $x_j$ is taken
first, followed by the norm in $x_i$.

To separate low and high vertical frequencies, choose a real, even,
smooth cutoff function $\chi\in C_c^\infty(\R)$, where
$C_c^\infty(\R)$ denotes the space of smooth functions with compact support.
The cutoff function satisfies
\[
\chi(\eta)=
\begin{cases}
1, & |\eta|\le 1,\\
0, & |\eta|\ge 2.
\end{cases}
\]
A smooth transition is allowed in the region $1<|\eta|<2$. Let $\xi$ and $\eta$ denote
the Fourier variables corresponding to $x_1$ and $x_2$, respectively.
Define the vertical frequency cutoff operator by
\begin{equation}\label{eq:P}
 \widehat{\mathcal P(f)}(\xi,\eta):=\chi(\eta)\widehat f(\xi,\eta).
\end{equation}
The Fourier multiplier $\mathcal P$ has a symbol
$\chi(\eta)$ that depends only on the vertical frequency.
Thus $\mathcal P$ cuts off only vertical frequencies,
leaving horizontal frequencies unrestricted.
Let $K$ be the one-dimensional convolution kernel associated with $\chi$:
\[
 K(z):=\frac{1}{2\pi}\int_{\R}e^{iz\eta}\chi(\eta)\dd\eta.
\]
Then
\[
 \mathcal P(f)(x_1,x_2)
 =\int_{\R}K(x_2-y_2)f(x_1,y_2)\dd y_2.
\]
Since $\chi$ is real, even, and smooth with compact support,
$K$ is a real, even Schwartz function. In particular, $K,K'\in L^2(\mathbb R)$, where $K'$ denotes
the derivative of $K$. The operator $\mathcal P$ commutes with
spatial derivatives. Its scale is fixed, and constants may
depend on this choice. For operators, define $[A,B]:=AB-BA$.

\subsection{Anisotropic estimates}
We first recall some anisotropic inequalities used to estimate
the nonlinear terms. The mixed-norm estimates follow from the
one-dimensional Sobolev inequality, while the triple-product
estimate see \cite[Lemma~2.2]{CaoWu2013}.
\begin{lemma}\label{lem:elementary}
Let $f,g,h\in L^2(\R^2)$. If $\partial_1f\in L^2(\R^2)$, then
\begin{equation}\label{eq:mixed}
 \norm f_{L_{x_1}^\infty L_{x_2}^2}
 +\norm f_{L_{x_2}^2L_{x_1}^\infty}
 \le C\norm f_{L^2}^{\frac{1}{2}}\norm{\partial_1f}_{L^2}^{\frac{1}{2}}.
\end{equation}
If $\partial_2g,\partial_1h\in L^2(\R^2)$, then
\begin{equation}\label{eq:triple}
 \int_{\R^2}|fgh|\dd x
 \le C\norm f_{L^2}
       (\norm g_{L^2}\norm{\partial_2g}_{L^2})^{\frac{1}{2}}
       (\norm h_{L^2}\norm{\partial_1h}_{L^2})^{\frac{1}{2}}.
\end{equation}
\end{lemma}
The following lemma provides estimates for the vertical
frequency decomposition.
\begin{lemma}[Estimates for the vertical frequency cutoff operator]\label{lem:cutoff}
Let $\mathcal P$ be defined by \eqref{eq:P}. For every
$f\in H^2(\R^2)$,
\begin{equation}\label{eq:low}
 \norm{\mathcal P(\partial_1f)}_{L^\infty}
 +\norm{\mathcal P(\partial_2f)}_{L^\infty}
 \le C\norm f_{H^2}.
\end{equation}
If, in addition, $\partial_2f\in H^2(\R^2)$, then
\begin{equation}\label{eq:high}
 \norm{(I-\mathcal P)(\partial_1f)}_{L^\infty}
 \le C\norm{\partial_2f}_{H^2}.
\end{equation}
Consequently,
\begin{equation}\label{eq:lipschitz}
 \norm{\nabla f}_{L^\infty}
 \le C\Bigl(\norm f_{H^2}+\norm{\partial_2f}_{H^2}\Bigr).
\end{equation}
The constant $C$ depends only on the fixed cutoff function $\chi$.
\end{lemma}
\begin{remark}
Estimates~\eqref{eq:low} and~\eqref{eq:high} bound the low
and high vertical frequency parts of $\partial_1f$ in
$L^\infty$ by $\|f\|_{H^2}$ and $\|\partial_2f\|_{H^2}$,
respectively.
These estimates play a key role in the energy argument. Specifically, they allow us to control the high vertical
frequency terms by the vertical dissipation, while the
remaining low vertical frequency interactions are treated
using a cubic energy correction that exploits the coupling
between velocity and temperature.
\end{remark}
\begin{proof}
By the convolution formula,
H\"older's inequality and \eqref{eq:mixed},
\begin{align*}
 \|\mathcal P(\partial_1f)\|_{L^\infty}
 \le& \|K\|_{L^2(\mathbb R)}
      \|\partial_1f\|_{L_{x_1}^\infty L_{x_2}^2}\\
 \le& C\|\partial_1f\|_{L^2}^{\frac12}
       \|\partial_1^2f\|_{L^2}^{\frac12}\\
 \le& C\|f\|_{H^2}.
\end{align*}
For the vertical derivative, the convolution formula and
integration by parts give
\[
\begin{aligned}
 \mathcal P(\partial_2f)(x_1,x_2)
 &=\int_{\mathbb R}K(x_2-y_2)
      \partial_{y_2}f(x_1,y_2)\,dy_2\\
 &=\int_{\mathbb R}K'(x_2-y_2)f(x_1,y_2)\,dy_2.
\end{aligned}
\]
Applying H\"older's inequality and
\eqref{eq:mixed}, we obtain
\begin{align*}
 \|\mathcal P(\partial_2f)\|_{L^\infty}
 \le& \|K'\|_{L^2(\mathbb R)}
      \|f\|_{L_{x_1}^\infty L_{x_2}^2}\\
 \le& C\|f\|_{L^2}^{\frac12}
       \|\partial_1f\|_{L^2}^{\frac12}\\
 \le& C\|f\|_{H^2}.
\end{align*}
Combining these two estimates proves \eqref{eq:low}.

We next prove \eqref{eq:high}. By Fourier inversion and
H\"older's inequality,
\begin{align*}
 &\|(I-\mathcal P)(\partial_1f)\|_{L^\infty}\\
 \le& C\int_{\mathbb R^2}
 |\xi|\,|1-\chi(\eta)|\,|\widehat f(\xi,\eta)|
 \,d\xi\,d\eta\\
 \le &C
 \left(\int_{\mathbb R^2}
 \frac{d\xi\,d\eta}{(1+\xi^2)(1+\eta^2)}\right)^{\frac12}
 \left(\int_{\mathbb R^2}
 (1+\xi^2)(1+\eta^2)\xi^2|1-\chi(\eta)|^2
 |\widehat f(\xi,\eta)|^2\,d\xi\,d\eta\right)^{\frac12}.
\end{align*}
The first integral is finite. Since $\chi(\eta)=1$ for
$|\eta|\le1$ and $1+\eta^2\le2\eta^2$ for $|\eta|>1$,
\[
 (1+\xi^2)(1+\eta^2)\xi^2|1-\chi(\eta)|^2
 \le C\eta^2(1+\xi^2+\eta^2)^2.
\]
It follows from Plancherel's theorem that
\[
 \|(I-\mathcal P)(\partial_1f)\|_{L^\infty}
 \le C\left(\int_{\mathbb R^2}
 \eta^2(1+\xi^2+\eta^2)^2
 |\widehat f(\xi,\eta)|^2\,d\xi\,d\eta\right)^{\frac12}
 \le C\|\partial_2f\|_{H^2}.
\]
This proves \eqref{eq:high}.

Finally, \eqref{eq:low} and \eqref{eq:high} yield
\begin{align*}
 \|\partial_1f\|_{L^\infty}
 \le& \|\mathcal P(\partial_1f)\|_{L^\infty}
    +\|(I-\mathcal P)(\partial_1f)\|_{L^\infty}\\
 \le& C\Bigl(\|f\|_{H^2}+\|\partial_2f\|_{H^2}\Bigr).
\end{align*}
The Sobolev embedding
$H^2(\mathbb R^2)\hookrightarrow L^\infty(\mathbb R^2)$
also gives
\[
 \|\partial_2f\|_{L^\infty}
 \le C\|\partial_2f\|_{H^2}.
\]
Together, these estimates prove \eqref{eq:lipschitz}.
\end{proof}
\begin{lemma}[Commutators with $\mathcal P$]\label{lem:commutator}
Let $v=v(x_1,x_2)$ be a scalar function with
$\partial_2v\in L_{x_1}^\infty L_{x_2}^2$, and define
\[
 [v,\mathcal P](f):=v\mathcal P(f)-\mathcal P(vf).
\]
For $f\in L^2$, we have
\begin{equation}\label{eq:comm-mixed}
 \norm{[v,\mathcal P](f)}_{L_{x_2}^\infty L_{x_1}^2}
 \le C\norm{\partial_2v}_{L_{x_1}^\infty L_{x_2}^2}
       \norm f_{L^2}.
\end{equation}
For $f\in L_{x_1}^\infty L_{x_2}^2$, we have
\begin{equation}\label{eq:comm-infty}
 \norm{[v,\mathcal P](f)}_{L^\infty}
 \le C\norm{\partial_2v}_{L_{x_1}^\infty L_{x_2}^2}
       \norm f_{L_{x_1}^\infty L_{x_2}^2}.
\end{equation}
The constant $C$ depends only on the fixed cutoff function $\chi$.
\end{lemma}

\begin{proof}
By the convolution formula, the change of variables
$z=x_2-y_2$, the fundamental theorem of calculus, and
H\"older's inequality, we obtain
\begin{align*}
 |[v,\mathcal P](f)(x_1,x_2)|
 =&\ \left|\int_{\R}K(x_2-y_2)
 \bigl(v(x_1,x_2)-v(x_1,y_2)\bigr)
 f(x_1,y_2)\dd y_2\right|\\
 =&\ \left|\int_{\R}K(z)
 \bigl(v(x_1,x_2)-v(x_1,x_2-z)\bigr)
 f(x_1,x_2-z)\dd z\right|\\
 \le&\ \int_{\R}|K(z)|
 \left|\int_{x_2-z}^{x_2}\partial_2v(x_1,s)\dd s\right|
 |f(x_1,x_2-z)|\dd z\\
 \le&\ \norm{\partial_2v(x_1,\cdot)}_{L^2(\R)}
 \int_{\R}|K(z)||z|^{\frac12}
 |f(x_1,x_2-z)|\dd z.
\end{align*}
Since $K$ is a Schwartz function,
\[
 \int_{\R}|z|\,|K(z)|^2\dd z<\infty.
\]

For \eqref{eq:comm-mixed}, by Minkowski's integral
inequality and H\"older's inequality, we obtain
\begin{align*}
 \norm{[v,\mathcal P](f)}_{L_{x_2}^\infty L_{x_1}^2}
 \le&\ \norm{\partial_2v}_{L_{x_1}^\infty L_{x_2}^2}
 \operatorname*{ess\,sup}_{x_2\in\R}
 \int_{\R}|K(z)||z|^{\frac12}
 \norm{f(\cdot,x_2-z)}_{L_{x_1}^2}\dd z\\
 \le&\ \norm{\partial_2v}_{L_{x_1}^\infty L_{x_2}^2}
 \left(\int_{\R}|z|\,|K(z)|^2\dd z\right)^{\frac12}
 \operatorname*{ess\,sup}_{x_2\in\R}
 \left(\int_{\R}
 \norm{f(\cdot,x_2-z)}_{L_{x_1}^2}^2\dd z\right)^{\frac12}\\
 \le&\ C\norm{\partial_2v}_{L_{x_1}^\infty L_{x_2}^2}
 \norm f_{L^2}.
\end{align*}
This proves \eqref{eq:comm-mixed}.

To prove \eqref{eq:comm-infty}, we apply H\"older's inequality,
\begin{align*}
 |[v,\mathcal P](f)(x_1,x_2)|
 \le&\ \norm{\partial_2v(x_1,\cdot)}_{L^2(\R)}
 \int_{\R}|K(z)||z|^{\frac12}|f(x_1,x_2-z)|\dd z\\
 \le&\ \norm{\partial_2v(x_1,\cdot)}_{L^2(\R)}
 \left(\int_{\R}|z|\,|K(z)|^2\dd z\right)^{\frac12}
 \left(\int_{\R}|f(x_1,x_2-z)|^2\dd z\right)^{\frac12}\\
 \le&\ C\norm{\partial_2v(x_1,\cdot)}_{L^2(\R)}
       \norm{f(x_1,\cdot)}_{L^2(\R)}.
\end{align*}
Taking the essential supremum over $x_1,x_2$ proves
\eqref{eq:comm-infty}.
\end{proof}

\section{Proof of Theorem~\ref{thm:main}}\label{sec:proof}

\subsection{Local existence and approximation}
Local existence and uniqueness for system~\eqref{eq:system}
with $H^2$ initial data can be established by a standard
approximation argument and anisotropic energy estimates,
following the approach of Cao and Wu \cite{CaoWu2013}.
The linear coupling terms cancel between the velocity
and temperature equations in the $H^2$ energy identity.
We recall the approximation procedure below as a preliminary
step toward the uniform-in-time $H^2$ stability estimate.
The local solution can be continued beyond a finite
time $T_*$ provided that
\begin{equation}\label{eq:local-continuation}
 \int_0^{T_*}
 \norm{\nabla(u,\theta)(t)}_{L^\infty}\dd t<\infty.
\end{equation}
Let $(u_0,\theta_0)$ satisfy the assumptions of
Theorem~\ref{thm:main}.
We approximate the initial data by
\[
 u_0^{(n)}=e^{n^{-2}\Delta}u_0,\qquad
 \theta_0^{(n)}=e^{n^{-2}\Delta}\theta_0,\qquad n\ge1.
\]
Here $e^{n^{-2}\Delta}$ denotes the heat semigroup on
$\mathbb R^2$ evaluated at time $n^{-2}$.
These data belong to $H^m$ for every integer $m\ge3$
and satisfy $\nabla\cdot u_0^{(n)}=0$.
Moreover,
\begin{equation}\label{eq:initial-approximation}
 \norm{(u_0^{(n)},\theta_0^{(n)})}_{H^2}
 \le \norm{(u_0,\theta_0)}_{H^2},
\end{equation}
and
\begin{equation}\label{eq:initial-convergence}
 (u_0^{(n)},\theta_0^{(n)})
 \longrightarrow (u_0,\theta_0)
 \quad\text{in }H^2.
\end{equation}
For each $n$, let $(u^{(n)},\theta^{(n)})$ be the local
solution of \eqref{eq:system} with initial data
$(u_0^{(n)},\theta_0^{(n)})$.
Higher regularity persists by the standard energy estimate:
for smooth solutions and every integer $m\ge3$,
\begin{equation}\label{eq:high-energy}
\begin{aligned}
 &\frac{1}{2}\frac{\mathrm d}{\mathrm dt}
       \norm{(u,\theta)}_{H^m}^2
 +\nu\norm{\partial_2u}_{H^m}^2
 +\kappa\norm{\partial_2\theta}_{H^m}^2\le
 C_m\norm{\nabla(u,\theta)}_{L^\infty}
       \norm{(u,\theta)}_{H^m}^2.
\end{aligned}
\end{equation}
Thus, the approximate solutions are smooth on their
intervals of existence.
Their initial $H^2$ norms are uniformly small by
\eqref{eq:initial-approximation}, while their higher
Sobolev norms may depend on $n$.

In the a priori estimates below, we omit the index $n$
and work with a smooth solution on its interval of existence.
Define
\begin{equation}\label{eq:E}
\begin{aligned}
 E(t)=&\sup_{0\le s\le t}\norm{(u,\theta)(s)}_{H^2}^2+\int_0^t\left(\nu\norm{\partial_2u(s)}_{H^2}^2
                  +\kappa\norm{\partial_2\theta(s)}_{H^2}^2\right)\dd s.
\end{aligned}
\end{equation}
Our aim is to establish the a priori estimate
\[
 E(t)\le C_0E(0)+C_1\bigl(E(t)^{\frac{3}{2}}+E(t)^2\bigr)
\]
and then close the estimate by a continuity argument for
sufficiently small initial data. The constants are independent
of the time interval and the approximation index.

\subsection{A priori \texorpdfstring{$H^2$}{H2} estimates}\label{sec:energy}
 By the norm equivalence
\begin{equation}\label{eq:equivalence}
 \norm f_{H^2}^2
 \asymp\norm f_{L^2}^2+\norm f_{\dot H^2}^2
 \asymp\norm f_{L^2}^2+\sum_{i=1}^2\norm{\partial_i^2f}_{L^2}^2,
\end{equation}
it suffices to estimate the $L^2$ and $\dot H^2$ norms of
$(u,\theta)$ separately. Applying the same equivalence to
$\partial_2f$ gives
\begin{equation}\label{eq:dissipation}
 \norm{\partial_2f}_{H^2}^2
 \asymp\norm{\partial_2f}_{L^2}^2
       +\sum_{i=1}^2\norm{\partial_2\partial_i^2f}_{L^2}^2,
\end{equation}
which also controls the full vertical dissipation.

Multiplying the equations in \eqref{eq:system} by $u$ and
$\theta$, respectively, integrating over $\R^2$, and using
$\nabla\cdot u=0$, we obtain
\begin{equation}\label{eq:L2}
\begin{aligned}
 &\norm{(u,\theta)(t)}_{L^2}^2
   +2\int_0^t\left(\nu\norm{\partial_2u}_{L^2}^2
                    +\kappa\norm{\partial_2\theta}_{L^2}^2\right)\dd s
 =\norm{(u_0,\theta_0)}_{L^2}^2.
\end{aligned}
\end{equation}
The transport and pressure terms vanish by incompressibility,
and the two linear coupling terms cancel.

We next estimate the $\dot H^2$-norm. Applying $\partial_i^2$,
$i=1,2$, to both equations, taking the $L^2$ inner products
with $\partial_i^2u$ and $\partial_i^2\theta$, respectively,
and summing over $i$, we obtain
\begin{equation}\label{eq:base}
\begin{aligned}
 &\frac12\frac{\dd}{\dd t}
 \sum_{i=1}^2\norm{\partial_i^2(u,\theta)}_{L^2}^2
 +\nu\sum_{i=1}^2\norm{\partial_2\partial_i^2u}_{L^2}^2
 +\kappa\sum_{i=1}^2\norm{\partial_2\partial_i^2\theta}_{L^2}^2\\
 =&I_1+I_2+I_3+I_4,
\end{aligned}
\end{equation}
where
\begin{align*}
 I_1:=&-\sum_{i=1}^2\int_{\R^2}
 \partial_i^2(u\cdot\nabla u)\cdot\partial_i^2u\dd x,\\
 I_2:=&-\sum_{i=1}^2\int_{\R^2}
 \partial_i^2(u\cdot\nabla\theta)\partial_i^2\theta\dd x,\\
 I_3:=&-\sum_{i=1}^2\int_{\R^2}
 \nabla\partial_i^2p\cdot\partial_i^2u\dd x,\\
 I_4:=&\sum_{i=1}^2\int_{\R^2}
 \left(\partial_i^2\theta\,\partial_i^2u_2
       -\partial_i^2u_2\,\partial_i^2\theta\right)\dd x.
\end{align*}
Integration by parts and $\nabla\cdot u=0$ yield
\[
 I_3=\sum_{i=1}^2\int_{\R^2}
 \partial_i^2p\,\partial_i^2(\nabla\cdot u)\dd x=0,
\]
and the two linear coupling terms in $I_4$ cancel, so $I_4=0$.
It remains to estimate $I_1$ and $I_2$.

To estimate $I_1$, we decompose it as
\begin{align*}
 I_1=&-\int_{\R^2}\partial_1^2(u\cdot\nabla u_1)
                       \partial_1^2u_1\dd x
      -\int_{\R^2}\partial_2^2(u\cdot\nabla u_1)
                       \partial_2^2u_1\dd x\\
 &-\int_{\R^2}\partial_2^2(u\cdot\nabla u_2)
                       \partial_2^2u_2\dd x
      -\int_{\R^2}\partial_1^2(u\cdot\nabla u_2)
                       \partial_1^2u_2\dd x\\
 =:&I_{11}+I_{12}+I_{13}+I_{14}.
\end{align*}
The divergence-free condition gives
\begin{equation}\label{eq:constraints}
 \partial_1u_1=-\partial_2u_2,\qquad
 \partial_1^2u_1=-\partial_1\partial_2u_2,\qquad
 \partial_1\partial_2u_1=-\partial_2^2u_2.
\end{equation}
For $I_{11}$, integrating by parts,
and using \eqref{eq:constraints}, we obtain
\begin{align*}
 I_{11}=&-\int_{\R^2}
 \left((\partial_1^2u\cdot\nabla)u_1
       +2(\partial_1u\cdot\nabla)\partial_1u_1\right)
       \partial_1^2u_1\dd x\\
 =&3\int_{\R^2}\partial_2u_2(\partial_1\partial_2u_2)^2\dd x
       +\int_{\R^2}\partial_2u_1\partial_1^2u_2\partial_1\partial_2u_2\dd x-2\int_{\R^2}\partial_1u_2\partial_2^2u_2\partial_1\partial_2u_2\dd x\\
 =&:I_{11,1}+I_{11,2}+I_{11,3}.
\end{align*}
By H\"older's inequality and
$H^2(\R^2)\hookrightarrow L^\infty(\R^2)$,
\begin{align*}
|I_{11,1}|\le&C\norm{\partial_2u_2}_{L^\infty}
                  \norm{\partial_1\partial_2u_2}_{L^2}^2
 \le C\norm u_{H^2}\norm{\partial_2u}_{H^2}^2,
\end{align*}
and
\begin{align*}
|I_{11,2}|\le&C\norm{\partial_2u_1}_{L^\infty}
                 \norm{\partial_1^2u_2}_{L^2}\norm{\partial_1\partial_2u_2}_{L^2}
 \le C\norm u_{H^2}\norm{\partial_2u}_{H^2}^2.
\end{align*}
For $I_{11,3}$, H\"older's inequality and
$H^1(\R^2)\hookrightarrow L^4(\R^2)$ yield
\begin{align*}
 |I_{11,3}|\le&C\norm{\partial_1u_2}_{L^4}
                   \norm{\partial_2^2u_2}_{L^4}\norm{\partial_1\partial_2u_2}_{L^2}
 \le C\norm u_{H^2}\norm{\partial_2u}_{H^2}^2.
\end{align*}
Therefore,
\[
 |I_{11}|\le C\norm u_{H^2}\norm{\partial_2u}_{H^2}^2.
\]

By the product rule and the transport cancellation,
\begin{align*}
 I_{12}=&-\int_{\R^2}
 \left((\partial_2^2u\cdot\nabla)u_1
       +2(\partial_2u\cdot\nabla)\partial_2u_1\right)\partial_2^2u_1\dd x\\
 =&-\int_{\R^2}\partial_2^2u_1\partial_1u_1\partial_2^2u_1\dd x
      -2\int_{\R^2}\partial_2u_1\partial_1\partial_2u_1\partial_2^2u_1\dd x\\
 &-\int_{\R^2}\partial_2^2u_2\partial_2u_1\partial_2^2u_1\dd x
      -2\int_{\R^2}\partial_2u_2(\partial_2^2u_1)^2\dd x\\
 =&-\int_{\R^2}\partial_2u_2(\partial_2^2u_1)^2\dd x+\int_{\R^2}\partial_2u_1\partial_2^2u_2\partial_2^2u_1\dd x.
\end{align*}
By H\"older's inequality and the Sobolev embedding
$H^2(\R^2)\hookrightarrow L^\infty(\R^2)$,
\begin{align*}
 |I_{12}|
 \le&\ \norm{\partial_2u_2}_{L^\infty}
          \norm{\partial_2^2u_1}_{L^2}^2
 +\norm{\partial_2u_1}_{L^\infty}
          \norm{\partial_2^2u_2}_{L^2}
          \norm{\partial_2^2u_1}_{L^2}\\
 \le&\ C\norm{\partial_2u}_{H^2}
          \norm{u}_{H^2}\norm{\partial_2u}_{H^2}\\
\le&\ C\norm{u}_{H^2}\norm{\partial_2u}_{H^2}^2.
\end{align*}

Expanding $I_{13}$, integrating by parts, and using
$\nabla\cdot u=0$, H\"older's inequality, and the Sobolev
embeddings $H^1(\R^2)\hookrightarrow L^4(\R^2)$ and
$H^2(\R^2)\hookrightarrow L^\infty(\R^2)$, we obtain
\begin{align*}
 |I_{13}|
 =&\ \left|
 -\int_{\R^2}\partial_2^2u_1\,\partial_1u_2\,
                    \partial_2^2u_2\dd x
 -2\int_{\R^2}\partial_2u_1\,\partial_1\partial_2u_2\,
                    \partial_2^2u_2\dd x
 -3\int_{\R^2}\partial_2u_2(\partial_2^2u_2)^2\dd x
 \right|\\
 \le&\ \norm{\partial_2^2u_1}_{L^4}
        \norm{\partial_1u_2}_{L^4}
        \norm{\partial_2^2u_2}_{L^2}+2\norm{\partial_2u_1}_{L^\infty}
        \norm{\partial_1\partial_2u_2}_{L^2}
        \norm{\partial_2^2u_2}_{L^2}
 +3\norm{\partial_2u_2}_{L^\infty}
        \norm{\partial_2^2u_2}_{L^2}^2\\
 \le&\ C\norm{\partial_2u}_{H^2}
        \norm{u}_{H^2}\norm{\partial_2u}_{H^2}\\
 =&\ C\norm{u}_{H^2}\norm{\partial_2u}_{H^2}^2.
\end{align*}

By the product rule, integration by parts, and \eqref{eq:constraints},
\begin{align*}
 I_{14}=&-\int_{\R^2}\left((\partial_1^2u\cdot\nabla)u_2
       +2(\partial_1u\cdot\nabla)\partial_1u_2\right)\partial_1^2u_2\dd x\\
 =&-\int_{\R^2}\partial_1^2u_1\partial_1u_2\partial_1^2u_2\dd x
    -\int_{\R^2}\partial_1^2u_2\partial_2u_2\partial_1^2u_2\dd x\\
 &-2\int_{\R^2}\partial_1u_1(\partial_1^2u_2)^2\dd x
    -2\int_{\R^2}\partial_1u_2\partial_1\partial_2u_2\partial_1^2u_2\dd x\\
 =&\int_{\R^2}\partial_2u_2(\partial_1^2u_2)^2\dd x
   -\int_{\R^2}\partial_1u_2\partial_1^2u_2\partial_1\partial_2u_2\dd x\\
 =&:I_{14,1}+I_{14,2}.
\end{align*}
By H\"older's inequality,
\[
 |I_{14,1}|\le C\norm{\partial_2u_2}_{L^\infty}\norm{\partial_1^2u_2}_{L^2}^2
\]
and
\[
 |I_{14,2}|\le C\norm{\partial_1u_2}_{L^\infty}
             \norm{\partial_1^2u_2}_{L^2}\norm{\partial_1\partial_2u_2}_{L^2}.
\]
The first bound contains only one factor controlled by the vertical dissipation, while the second involves \(\|\partial_1u_2\|_{L^\infty}\), which is not controlled by the \(H^2\) norm.

To estimate $I_2$, we decompose it as
\begin{align*}
 I_2=&-\int_{\R^2}\partial_2^2(u\cdot\nabla\theta)
                       \partial_2^2\theta\dd x
      -\int_{\R^2}\partial_1^2(u\cdot\nabla\theta)
                       \partial_1^2\theta\dd x\\
 =&:I_{21}+I_{22}.
\end{align*}
Using the same expansion and estimates as for $I_{13}$, we obtain
\begin{align*}
 |I_{21}|
 =&\ \left|
 -\int_{\R^2}\partial_2^2u_1\,\partial_1\theta\,
                   \partial_2^2\theta\dd x
 -2\int_{\R^2}\partial_2u_1\,\partial_1\partial_2\theta\,
                   \partial_2^2\theta\dd x\right.\\
 &\quad\left.
 -\int_{\R^2}\partial_2^2u_2\,\partial_2\theta\,
                   \partial_2^2\theta\dd x
 -2\int_{\R^2}\partial_2u_2(\partial_2^2\theta)^2\dd x
 \right|\\
 \le&\
 \left(
 \norm{\partial_2^2u_1}_{L^4}\norm{\partial_1\theta}_{L^4}
 +\norm{\partial_2^2u_2}_{L^4}\norm{\partial_2\theta}_{L^4}
 \right)\norm{\partial_2^2\theta}_{L^2}\\
 &+2\norm{\partial_2u_1}_{L^\infty}
       \norm{\partial_1\partial_2\theta}_{L^2}
       \norm{\partial_2^2\theta}_{L^2}
 +2\norm{\partial_2u_2}_{L^\infty}
       \norm{\partial_2^2\theta}_{L^2}^2\\
 \le&\ C\norm{\partial_2u}_{H^2}
         \norm{\theta}_{H^2}\norm{\partial_2\theta}_{H^2}\\
 \le&\ C\norm{(u,\theta)}_{H^2}
         \norm{\partial_2(u,\theta)}_{H^2}^2.
\end{align*}
Similarly, the horizontal temperature term expands as
\begin{align*}
 I_{22}=&-\int_{\R^2}\left((\partial_1^2u\cdot\nabla)\theta
       +2(\partial_1u\cdot\nabla)\partial_1\theta\right)\partial_1^2\theta\dd x\\
 =&2\int_{\R^2}\partial_2u_2(\partial_1^2\theta)^2\dd x
   -\int_{\R^2}\partial_2\theta\partial_1^2u_2\partial_1^2\theta\dd x\\
 &-2\int_{\R^2}\partial_1u_2\partial_1^2\theta\partial_1\partial_2\theta\dd x
   +\int_{\R^2}\partial_1\theta\partial_1^2\theta\partial_1\partial_2u_2\dd x\\
 =&:I_{22,1}+I_{22,2}+I_{22,3}+I_{22,4}.
\end{align*}
H\"older's inequality gives the following four estimates:
\[
|I_{22,1}|\le C\norm{\partial_2u_2}_{L^\infty}\norm{\partial_1^2\theta}_{L^2}^2
 \le C\norm{\partial_2u}_{H^2}\norm\theta_{H^2}^2.
\]
\[
|I_{22,2}|\le C\norm{\partial_2\theta}_{L^\infty}
       \norm{\partial_1^2u_2}_{L^2}\norm{\partial_1^2\theta}_{L^2}
 \le C\norm{\partial_2\theta}_{H^2}\norm u_{H^2}\norm\theta_{H^2}.
\]
\[
|I_{22,3}|\le C\norm{\partial_1u_2}_{L^\infty}
       \norm{\partial_1^2\theta}_{L^2}\norm{\partial_1\partial_2\theta}_{L^2}.
\]
\[
|I_{22,4}|\le C\norm{\partial_1\theta}_{L^\infty}
       \norm{\partial_1^2\theta}_{L^2}\norm{\partial_1\partial_2u_2}_{L^2}.
\]
Combining the estimates for \(I_{11}\), \(I_{12}\), \(I_{13}\), and \(I_{21}\), we obtain
\[
|I_{11}|+|I_{12}|+|I_{13}|+|I_{21}|
\le C\|(u,\theta)\|_{H^2}
      \|\partial_2(u,\theta)\|_{H^2}^{2}.
\]
It remains to control \(I_{14}\) and \(I_{22}\). 
Using the cutoff operator \(\mathcal P\) defined in \eqref{eq:P}, we decompose \(I_{14}\) as
\[
\begin{aligned}
I_{14}
=&\int_{\mathbb R^2}
\mathcal P(\partial_2u_2)(\partial_1^2u_2)^2\,\mathrm dx
-\int_{\mathbb R^2}
\mathcal P(\partial_1u_2)\partial_1^2u_2
\partial_1\partial_2u_2\,\mathrm dx\\
&+\int_{\mathbb R^2}
(I-\mathcal P)(\partial_2u_2)(\partial_1^2u_2)^2\,\mathrm dx
-\int_{\mathbb R^2}
(I-\mathcal P)(\partial_1u_2)\partial_1^2u_2
\partial_1\partial_2u_2\,\mathrm dx.
\end{aligned}
\]
Define
\[
\begin{aligned}
I_{14,\mathcal P}
:=&\int_{\mathbb R^2}
\mathcal P(\partial_2u_2)(\partial_1^2u_2)^2\,\mathrm dx
-\int_{\mathbb R^2}
\mathcal P(\partial_1u_2)\partial_1^2u_2
\partial_1\partial_2u_2\,\mathrm dx\\
=:&I_{14,1,\mathcal P}+I_{14,2,\mathcal P}.
\end{aligned}
\]
Similarly,
\[
\begin{aligned}
I_{22}
=&\,2\int_{\mathbb R^2}
\mathcal P(\partial_2u_2)(\partial_1^2\theta)^2\,\mathrm dx
-\int_{\mathbb R^2}
\mathcal P(\partial_2\theta)\partial_1^2u_2
\partial_1^2\theta\,\mathrm dx\\
&-2\int_{\mathbb R^2}
\mathcal P(\partial_1u_2)\partial_1^2\theta
\partial_1\partial_2\theta\,\mathrm dx
+\int_{\mathbb R^2}
\mathcal P(\partial_1\theta)\partial_1^2\theta
\partial_1\partial_2u_2\,\mathrm dx\\
&+2\int_{\mathbb R^2}
(I-\mathcal P)(\partial_2u_2)(\partial_1^2\theta)^2\,\mathrm dx
-\int_{\mathbb R^2}
(I-\mathcal P)(\partial_2\theta)\partial_1^2u_2
\partial_1^2\theta\,\mathrm dx\\
&-2\int_{\mathbb R^2}
(I-\mathcal P)(\partial_1u_2)\partial_1^2\theta
\partial_1\partial_2\theta\,\mathrm dx
+\int_{\mathbb R^2}
(I-\mathcal P)(\partial_1\theta)\partial_1^2\theta
\partial_1\partial_2u_2\,\mathrm dx.
\end{aligned}
\]
Define
\[
\begin{aligned}
I_{22,\mathcal P}
:=&\,2\int_{\mathbb R^2}
\mathcal P(\partial_2u_2)(\partial_1^2\theta)^2\,\mathrm dx
-\int_{\mathbb R^2}
\mathcal P(\partial_2\theta)\partial_1^2u_2
\partial_1^2\theta\,\mathrm dx\\
&-2\int_{\mathbb R^2}
\mathcal P(\partial_1u_2)\partial_1^2\theta
\partial_1\partial_2\theta\,\mathrm dx
+\int_{\mathbb R^2}
\mathcal P(\partial_1\theta)\partial_1^2\theta
\partial_1\partial_2u_2\,\mathrm dx\\
=:&\,I_{22,1,\mathcal P}+I_{22,2,\mathcal P}
     +I_{22,3,\mathcal P}+I_{22,4,\mathcal P}.
\end{aligned}
\]
Replacing $\mathcal P$ by $I-\mathcal P$ in
$I_{14,\mathcal P}$ and $I_{22,\mathcal P}$ gives
$I_{14}-I_{14,\mathcal P}$ and $I_{22}-I_{22,\mathcal P}$,
respectively.

By H\"older's inequality and Lemma~\ref{lem:cutoff}, we obtain
\[
\begin{aligned}
|I_{14,2}-I_{14,2,\mathcal P}|
=&\left|
\int_{\mathbb R^2}
(I-\mathcal P)(\partial_1u_2)
\partial_1^2u_2\,\partial_1\partial_2u_2\,dx
\right|\\
\le&
\|(I-\mathcal P)(\partial_1u_2)\|_{L^\infty}
\|\partial_1^2u_2\|_{L^2}
\|\partial_1\partial_2u_2\|_{L^2}\\
\le&
C\|\partial_2u\|_{H^2}
 \|u\|_{H^2}
 \|\partial_2u\|_{H^2}\\
\le&
C\|(u,\theta)\|_{H^2}
\|\partial_2(u,\theta)\|_{H^2}^2.
\end{aligned}
\]
Similarly,
\[
\begin{aligned}
|I_{22,3}-I_{22,3,\mathcal P}|
=&2\left|
\int_{\mathbb R^2}
(I-\mathcal P)(\partial_1u_2)
\partial_1^2\theta\,\partial_1\partial_2\theta\,dx
\right|\\
\le&
2\|(I-\mathcal P)(\partial_1u_2)\|_{L^\infty}
\|\partial_1^2\theta\|_{L^2}
\|\partial_1\partial_2\theta\|_{L^2}\\
\le&
C\|\partial_2u\|_{H^2}
 \|\theta\|_{H^2}
 \|\partial_2\theta\|_{H^2}\\
\le&
C\|(u,\theta)\|_{H^2}
 \|\partial_2(u,\theta)\|_{H^2}^{2},
\end{aligned}
\]
and
\begin{align*}
 |I_{22,4}-I_{22,4,\mathcal P}|
 = &\left|\int (I-\mathcal P)(\partial_1\theta)\,
                   \partial_1^2\theta\partial_1\partial_2u_2\dd x\right|\\
 \le&\norm{(I-\mathcal P)(\partial_1\theta)}_{L^\infty}
           \norm{\partial_1^2\theta}_{L^2}\norm{\partial_1\partial_2u_2}_{L^2}\\
 \le& C\norm{\partial_2\theta}_{H^2}\norm{\theta}_{H^2}
           \norm{\partial_2u}_{H^2}\\
 \le& C\norm{(u,\theta)}_{H^2}\norm{\partial_2(u,\theta)}_{H^2}^2.
\end{align*}
We have used \eqref{eq:high} with $f=\theta$ in the second inequality.

To estimate $I_{14,1}-I_{14,1,\mathcal P}$,
$I_{22,1}-I_{22,1,\mathcal P}$, and
$I_{22,2}-I_{22,2,\mathcal P}$, let $\mathcal P_0$
be the Fourier multiplier operator with symbol $\chi(8\eta)$.
The vertical Fourier supports of
$\mathcal P_0(\partial_1^2u_2)$ and
$\mathcal P_0(\partial_1^2\theta)$ are contained in
$|\eta|\le\frac14$, so the products of any two of these
factors have vertical Fourier support in $|\eta|\le\frac12$.
Since the Fourier transforms of
$(I-\mathcal P)(\partial_2u_2)$ and
$(I-\mathcal P)(\partial_2\theta)$ vanish for $|\eta|\le1$,
their integrals against these products are zero.
In particular,
\[
\int_{\mathbb R^2}
(I-\mathcal P)(\partial_2u_2)
\Bigl(\mathcal P_0(\partial_1^2u_2)\Bigr)^2\,dx=0.
\]
Moreover, $\chi(8\eta)=1$ for $|\eta|\le\frac18$, and hence
$|1-\chi(8\eta)|\le C|\eta|$.
By Plancherel's theorem, we obtain
\[
\begin{aligned}
&\|(I-\mathcal P_0)(\partial_1^2u_2)\|_{L^2}
+\|(I-\mathcal P_0)(\partial_1^2\theta)\|_{L^2}\\
\le&
C\Bigl(
\|\partial_1^2\partial_2u_2\|_{L^2}
+\|\partial_1^2\partial_2\theta\|_{L^2}
\Bigr)\\
\le&
C\|\partial_2(u,\theta)\|_{H^2}.
\end{aligned}
\]
For $I_{14,1}-I_{14,1,\mathcal P}$, frequency support
separation, H\"older's inequality, the $L^2$ boundedness
of $\mathcal P_0$, and the preceding estimates yield
\begin{align*}
 |I_{14,1}-I_{14,1,\mathcal P}|
 = &\left|\int_{\R^2}(I-\mathcal P)(\partial_2u_2)
                  (\partial_1^2u_2)^2\dd x\right|\\
 =&\ \left|\int_{\R^2}(I-\mathcal P)(\partial_2u_2)
       (I-\mathcal P_0)(\partial_1^2u_2)
       \Bigl(\partial_1^2u_2
             +\mathcal P_0(\partial_1^2u_2)\Bigr)\dd x\right|\\
 \le&\ C\norm{(I-\mathcal P)(\partial_2u_2)}_{L^\infty}
       \norm{(I-\mathcal P_0)(\partial_1^2u_2)}_{L^2}
       \norm{\partial_1^2u_2}_{L^2}\\
 \le&\ C\norm{\partial_2u}_{H^2}
       \norm{\partial_2u}_{H^2}\norm{u}_{H^2}\\
 \le&\ C\norm{(u,\theta)}_{H^2}
       \norm{\partial_2(u,\theta)}_{H^2}^2.
\end{align*}
The same argument gives
\begin{align*}
 |I_{22,1}-I_{22,1,\mathcal P}|
 = &2\left|\int (I-\mathcal P)(\partial_2u_2)\,
                          (\partial_1^2\theta)^2\dd x\right|\\
 =&2\left|\int (I-\mathcal P)(\partial_2u_2)\,
       (I-\mathcal P_0)(\partial_1^2\theta)
       \Bigl(\partial_1^2\theta+\mathcal P_0(\partial_1^2\theta)\Bigr)\dd x\right|\\
 \le& C\norm{(I-\mathcal P)(\partial_2u_2)}_{L^\infty}
       \norm{(I-\mathcal P_0)(\partial_1^2\theta)}_{L^2}
       \norm{\partial_1^2\theta}_{L^2}\\
\le&
C\|\partial_2u\|_{H^2}
 \|\partial_2\theta\|_{H^2}
 \|\theta\|_{H^2}\\
\le&
C\|(u,\theta)\|_{H^2}
 \|\partial_2(u,\theta)\|_{H^2}^{2}.
\end{align*}
For $I_{22,2}-I_{22,2,\mathcal P}$, frequency support
separation, H\"older's inequality, the $L^2$ boundedness
of $\mathcal P_0$, and the preceding estimates yield
\begin{align*}
 |I_{22,2}-I_{22,2,\mathcal P}|
 = &\left|\int_{\R^2}(I-\mathcal P)(\partial_2\theta)
       \partial_1^2u_2\,\partial_1^2\theta\dd x\right|\\
 =&\ \left|\int_{\R^2}(I-\mathcal P)(\partial_2\theta)
 \Biggl(\begin{aligned}
       &(I-\mathcal P_0)(\partial_1^2u_2)\,\partial_1^2\theta\\
       &+\mathcal P_0(\partial_1^2u_2)
        (I-\mathcal P_0)(\partial_1^2\theta)
 \end{aligned}\Biggr)\dd x\right|\\
 \le&\ C\norm{(I-\mathcal P)(\partial_2\theta)}_{L^\infty}\\
 &\times\biggl(
       \norm{(I-\mathcal P_0)(\partial_1^2u_2)}_{L^2}
       \norm{\partial_1^2\theta}_{L^2}+\norm{\partial_1^2u_2}_{L^2}
        \norm{(I-\mathcal P_0)(\partial_1^2\theta)}_{L^2}
 \biggr)\\
 \le&\ C\norm{\partial_2\theta}_{H^2}
 \biggl(
       \norm{\partial_2u}_{H^2}\norm{\theta}_{H^2}
       +\norm{u}_{H^2}\norm{\partial_2\theta}_{H^2}
 \biggr)\\
 \le&\ C\norm{(u,\theta)}_{H^2}
       \norm{\partial_2(u,\theta)}_{H^2}^2.
\end{align*}
Combining these six estimates, we obtain
\begin{equation}\label{eq:Nh}
\begin{aligned}
 |I_{14}-I_{14,\mathcal P}|+|I_{22}-I_{22,\mathcal P}|
 \le&\sum_{j=1}^2|I_{14,j}-I_{14,j,\mathcal P}|
      +\sum_{j=1}^4|I_{22,j}-I_{22,j,\mathcal P}|\\
 \le&C\norm{(u,\theta)}_{H^2}\norm{\partial_2(u,\theta)}_{H^2}^2.
\end{aligned}
\end{equation}
Integrating \eqref{eq:base}, combining it with \eqref{eq:L2},
and using the estimates for $I_{11}$, $I_{12}$, $I_{13}$,
and $I_{21}$, together with \eqref{eq:Nh}
and the norm equivalences, we obtain
\begin{equation}\label{eq:energy-time-reduction}
 E(t)\le CE(0)+C_{\nu,\kappa}E(t)^{\frac{3}{2}}
       +C\sup_{0\le\tau\le t}\left|\int_0^\tau (I_{14,\mathcal P}+I_{22,\mathcal P})(s)\dd s\right|.
\end{equation}
Only the terms with low vertical frequency coefficients
remain. To control their time integral, we exploit the
coupling terms $\theta$ and $-u_2$ in
\eqref{eq:coupling} and seek a cubic correction whose
coupling contributions upon differentiation cancel
$I_{14,\mathcal P}+I_{22,\mathcal P}$.
This leads to the following choice.
\begin{equation}\label{eq:Q}
\begin{aligned}
 Q=&\int\mathcal P(\partial_2 \theta)\Bigl(2(\partial_1^2 u_2)^2 +(\partial_1^2 \theta)^2 \Bigr)\dd x
        -\int\mathcal P(\partial_2 u_2)\,\partial_1^2 u_2 \partial_1^2 \theta\dd x \\
 &+\int\mathcal P(\partial_1 u_2)\,\partial_1^2 u_2 \partial_1\partial_2 \theta\dd x
        -\int\mathcal P(\partial_1 \theta)\Bigl(2\partial_1^2 u_2 \partial_1\partial_2 u_2
                                      +\partial_1^2 \theta \partial_1\partial_2 \theta \Bigr)\dd x.
\end{aligned}
\end{equation}
The first integral uses the coupling term $-u_2$ in the
temperature equation to generate terms with coefficient
$\mathcal P(\partial_2u_2)$.
The second adjusts their relative weights and supplies
the cross term with coefficient $\mathcal P(\partial_2\theta)$.
The third generates mixed-derivative terms with coefficient
$\mathcal P(\partial_1u_2)$, while the fourth completes
the required combination and cancels the additional cross
term produced by the third.
Thus the four integrals are chosen in pairs to match
the low vertical frequency interactions.

To estimate the remaining time integral, we write
\begin{equation}\label{eq:closure}
\begin{aligned}
\int_0^\tau(I_{14,\mathcal P}+I_{22,\mathcal P})(s)\dd s
=&Q(0)-Q(\tau)+\int_0^\tau
 \bigl(Q'+I_{14,\mathcal P}+I_{22,\mathcal P}\bigr)(s)\dd s,
 \qquad 0\le\tau\le t.
\end{aligned}
\end{equation}
By H\"older's inequality and Lemma~\ref{lem:cutoff}, the boundary terms satisfy
\begin{equation}\label{eq:Qsmall}
\begin{aligned}
 |Q(t)|
 \le& C\Bigl(\norm{\mathcal P(\partial_1(u_2,\theta))}_{L^\infty}
          +\norm{\mathcal P(\partial_2(u_2,\theta))}_{L^\infty}\Bigr)\Bigl(\norm{\partial_1^2(u_2,\theta)}_{L^2}^2
                  +\norm{\partial_1\partial_2(u_2,\theta)}_{L^2}^2\Bigr)\\
 \le& C\norm{(u,\theta)(t)}_{H^2}^3
 \le CE(t)^{\frac32}.
\end{aligned}
\end{equation}
Consequently,
\[
 |Q(0)|+\sup_{0\le\tau\le t}|Q(\tau)|
 \le C\bigl(E(0)^{\frac{3}{2}}+E(t)^{\frac{3}{2}}\bigr)
 \le CE(t)^{\frac{3}{2}}.
\]
It remains to estimate the last integral in \eqref{eq:closure}.
To this end, we compute $Q'(t)$ and combine its coupling terms
with $I_{14,\mathcal P}+I_{22,\mathcal P}$.

Applying $\partial_1$, $\partial_2$, $\partial_1^2$,
and $\partial_1\partial_2$ separately to both equations
in \eqref{eq:coupling}, and using \eqref{eq:constraints},
we obtain
\begin{equation}\label{eq:first}
\left\{
\begin{aligned}
&(\partial_t+u\cdot\nabla)\partial_1u_2
=\partial_1\theta-\partial_1\partial_2p
  +\nu\partial_1\partial_2^2u_2,\\
&(\partial_t+u\cdot\nabla)\partial_1\theta
=-\partial_1u_2+\partial_2u_2\partial_1\theta
  -\partial_1u_2\partial_2\theta
  +\kappa\partial_1\partial_2^2\theta.
\end{aligned}
\right.
\end{equation}
\begin{equation}\label{eq:first-vertical}
\left\{
\begin{aligned}
&(\partial_t+u\cdot\nabla)\partial_2u_2
=\partial_2\theta-\partial_2^2p
  -\partial_2u_1\partial_1u_2-(\partial_2u_2)^2
  +\nu\partial_2^3u_2,\\
&(\partial_t+u\cdot\nabla)\partial_2\theta
=-\partial_2u_2-\partial_2u_1\partial_1\theta
  -\partial_2u_2\partial_2\theta
  +\kappa\partial_2^3\theta.
\end{aligned}
\right.
\end{equation}
\begin{equation}\label{eq:second}
\left\{
\begin{aligned}
&(\partial_t+u\cdot\nabla)\partial_1^2u_2
=\partial_1^2\theta-\partial_1^2\partial_2p
  +\partial_2u_2\partial_1^2u_2
  -\partial_1u_2\partial_1\partial_2u_2
  +\nu\partial_1^2\partial_2^2u_2,\\
&(\partial_t+u\cdot\nabla)\partial_1^2\theta
=-\partial_1^2u_2
  +\partial_1\partial_2u_2\partial_1\theta
  +2\partial_2u_2\partial_1^2\theta-2\partial_1u_2\partial_1\partial_2\theta
  -\partial_2\theta\partial_1^2u_2
  +\kappa\partial_1^2\partial_2^2\theta.
\end{aligned}
\right.
\end{equation}

\begin{equation}\label{eq:second-mixed}
\left\{
\begin{aligned}
&(\partial_t+u\cdot\nabla)\partial_1\partial_2u_2
=\partial_1\partial_2\theta-\partial_1\partial_2^2p
-\partial_2u_1\partial_1^2u_2
-\partial_2u_2\partial_1\partial_2u_2
+\nu\partial_1\partial_2^3u_2,\\
&(\partial_t+u\cdot\nabla)\partial_1\partial_2\theta
=-\partial_1\partial_2u_2
-\partial_1\partial_2u_1\partial_1\theta
-\partial_2u_1\partial_1^2\theta
-\partial_1\partial_2u_2\partial_2\theta
-\partial_1u_2\partial_2^2\theta
+\kappa\partial_1\partial_2^3\theta.
\end{aligned}
\right.
\end{equation}
For a coefficient of the form $\mathcal P(f)$,
\begin{equation}\label{eq:projected}
\begin{aligned}
 (\partial_t+u\cdot\nabla)\mathcal P(f)
 =&\mathcal P\bigl((\partial_t+u\cdot\nabla)f\bigr)
   +[u\cdot\nabla,\mathcal P](f),
\end{aligned}
\end{equation}
where $ [u\cdot\nabla,\mathcal P](f)
 =[u_1,\mathcal P](\partial_1f)+[u_2,\mathcal P](\partial_2f).$
Since $\nabla\cdot u=0$, the integral of a transport term vanishes. We may therefore differentiate each integrand in $Q$ with $\partial_t+u\cdot\nabla$. We first collect the linear coupling terms in \eqref{eq:first}--\eqref{eq:second-mixed}.

For the first two integrals in \eqref{eq:Q}, the product rule gives
\[
\begin{aligned}
&\frac{d}{dt}\Biggl(
\int_{\mathbb R^2}
\mathcal P(\partial_2\theta)
\Bigl(2(\partial_1^2u_2)^2
      +(\partial_1^2\theta)^2\Bigr)\,dx
-\int_{\mathbb R^2}
\mathcal P(\partial_2u_2)
\partial_1^2u_2\,\partial_1^2\theta\,dx
\Biggr)\\
={}&
\int_{\mathbb R^2}
\mathcal P(\partial_2\partial_t\theta)
\Bigl(2(\partial_1^2u_2)^2
      +(\partial_1^2\theta)^2\Bigr)\,dx+\int_{\mathbb R^2}
\mathcal P(\partial_2\theta)
\Bigl(
4\partial_1^2u_2\,\partial_1^2\partial_tu_2
+2\partial_1^2\theta\,\partial_1^2\partial_t\theta
\Bigr)\,dx\\
&-\int_{\mathbb R^2}
\mathcal P(\partial_2\partial_tu_2)
\partial_1^2u_2\,\partial_1^2\theta\,dx-\int_{\mathbb R^2}
\mathcal P(\partial_2u_2)
\Bigl(
(\partial_1^2\partial_tu_2)\partial_1^2\theta
+\partial_1^2u_2\,(\partial_1^2\partial_t\theta)
\Bigr)\,dx.
\end{aligned}
\]
Substituting
\[
\begin{aligned}
\partial_tu_2
&=\theta-u\cdot\nabla u_2-\partial_2p
  +\nu\partial_2^2u_2,\\
\partial_t\theta
&=-u_2-u\cdot\nabla\theta
  +\kappa\partial_2^2\theta
\end{aligned}
\]
from \eqref{eq:coupling}, we first collect the contributions
from $\theta$ and $-u_2$. These are
\[
\begin{aligned}
&-\int_{\mathbb R^2}
\mathcal P(\partial_2u_2)
\Bigl(2(\partial_1^2u_2)^2
      +(\partial_1^2\theta)^2\Bigr)\,dx+\int_{\mathbb R^2}
\mathcal P(\partial_2\theta)
\Bigl(
4\partial_1^2u_2\,\partial_1^2\theta
-2\partial_1^2\theta\,\partial_1^2u_2
\Bigr)\,dx\\
&-\int_{\mathbb R^2}
\mathcal P(\partial_2\theta)
\partial_1^2u_2\,\partial_1^2\theta\,dx-\int_{\mathbb R^2}
\mathcal P(\partial_2u_2)
\Bigl((\partial_1^2\theta)^2
      -(\partial_1^2u_2)^2\Bigr)\,dx\\
={}&-\int_{\mathbb R^2}
\mathcal P(\partial_2u_2)
\Bigl((\partial_1^2u_2)^2
      +2(\partial_1^2\theta)^2\Bigr)\,dx+\int_{\mathbb R^2}
\mathcal P(\partial_2\theta)
\partial_1^2u_2\,\partial_1^2\theta\,dx.
\end{aligned}
\]

For the last two integrals, the terms with
$\mathcal P(\partial_1 \theta)\partial_1^2 u_2 \partial_1\partial_2 \theta$ cancel, leaving
\[
 \int\mathcal P(\partial_1 u_2)
       \Bigl(\partial_1^2 u_2 \partial_1\partial_2 u_2 +2\partial_1^2 \theta \partial_1\partial_2 \theta \Bigr)\dd x
 -\int\mathcal P(\partial_1 \theta)\partial_1^2 \theta \partial_1\partial_2 u_2\dd x .
\]
Combining these identities, we find that the coupling terms
in $Q'$ sum to $-I_{14,\mathcal P}-I_{22,\mathcal P}$.

It remains to estimate the diffusion, pressure, and nonlinear terms in the time derivative of $Q$.
\begin{proposition}\label{prop:Q}
For every smooth solution,
\begin{equation}\label{eq:Qprime}
 \left|Q'+I_{14,\mathcal P}+I_{22,\mathcal P}\right|
 \le C_{\nu,\kappa}
     \Bigl(\norm{(u,\theta)}_{H^2}+\norm{(u,\theta)}_{H^2}^2\Bigr)\norm{\partial_2(u,\theta)}_{H^2}^2.
\end{equation}
\end{proposition}

\begin{proof}
All spatial integrals below are taken over $\R^2$. Differentiating
\eqref{eq:Q} using \eqref{eq:first}--\eqref{eq:projected} gives
\begin{equation}\label{eq:Qsix}
 Q'+I_{14,\mathcal P}+I_{22,\mathcal P}
 =:J_1+J_2+J_3+J_4+J_5+J_6.
\end{equation}
Here $J_1$, $J_2$, and $J_3$ are the diffusion, pressure, and
transport commutator terms, respectively. The remaining nonlinear
terms are grouped into $J_4$, $J_5$, and $J_6$. We write out and
estimate each group in turn.

\medskip
\noindent\textbf{Estimate of $J_1$.}
The diffusion contribution is
\begin{align*}
J_1=&\kappa\int\mathcal P(\partial_2^3\theta)
 \Bigl(2(\partial_1^2u_2)^2+(\partial_1^2\theta)^2\Bigr)\dd x-\nu\int\mathcal P(\partial_2^3u_2)
 \partial_1^2u_2\partial_1^2\theta\dd x\\
&+\nu\int\mathcal P(\partial_1\partial_2^2u_2)
 \partial_1^2u_2\partial_1\partial_2\theta\dd x-\kappa\int\mathcal P(\partial_1\partial_2^2\theta)
 \Bigl(2\partial_1^2u_2\partial_1\partial_2u_2
       +\partial_1^2\theta\partial_1\partial_2\theta\Bigr)\dd x\\
&+\nu\int\Bigl(4\mathcal P(\partial_2\theta)\partial_1^2u_2
 -2\mathcal P(\partial_1\theta)\partial_1\partial_2u_2
 +\mathcal P(\partial_1u_2)\partial_1\partial_2\theta
 -\mathcal P(\partial_2u_2)\partial_1^2\theta\Bigr)\partial_1^2\partial_2^2u_2\dd x\\
&+\kappa\int\Bigl(2\mathcal P(\partial_2\theta)\partial_1^2\theta
 -\mathcal P(\partial_1\theta)\partial_1\partial_2\theta
 -\mathcal P(\partial_2u_2)\partial_1^2u_2\Bigr)
 \partial_1^2\partial_2^2\theta\dd x\\
&+\kappa\int\Bigl(\mathcal P(\partial_1u_2)\partial_1^2u_2
 -\mathcal P(\partial_1\theta)\partial_1^2\theta\Bigr)
 \partial_1\partial_2^3\theta\dd x-2\nu\int\mathcal P(\partial_1\theta)
 \partial_1^2u_2\partial_1\partial_2^3u_2\dd x.
\end{align*}
Each monomial in $Q$ has the form $\int f h k\dd x$, where $f$ is a first derivative to which $\mathcal P$ has been applied and $h,k$ are second derivatives. If their diffusion coefficients are $\alpha,\beta,\gamma\in\{\nu,\kappa\}$, then
\begin{align*}
 &\alpha\int \partial_2^2 f hk\dd x+\beta\int f\partial_2^2 h k\dd x+\gamma\int fh\partial_2^2 k\dd x \\
 =&-(\alpha+\beta)\int \partial_2 f \partial_2 h k\dd x
          -(\alpha+\gamma)\int \partial_2 f h\partial_2 k\dd x
          -(\beta+\gamma)\int f\partial_2 h \partial_2 k\dd x .
\end{align*}
By Lemma~\ref{lem:cutoff},
\[
\norm f_{L^\infty}+\norm{(h,k)}_{L^2}\le C\norm{(u,\theta)}_{H^2},
\]
and
\[
\norm{\partial_2 f}_{L^\infty}+\norm{(\partial_2 h,\partial_2 k)}_{L^2}\le C\norm{\partial_2(u,\theta)}_{H^2}.
\]
H\"older's inequality therefore bounds this contribution by
\begin{align*}
 &C_{\nu,\kappa}\Bigl(\norm{\partial_2 f}_{L^\infty}
            (\norm{\partial_2 h}_{L^2}\norm k_{L^2}+\norm h_{L^2}\norm{\partial_2 k}_{L^2})
           +\norm f_{L^\infty}\norm{\partial_2 h}_{L^2}\norm{\partial_2 k}_{L^2}\Bigr)\\
 \le& C_{\nu,\kappa}\norm{(u,\theta)}_{H^2}
                         \norm{\partial_2(u,\theta)}_{H^2}^2.
\end{align*}
Applying this estimate to the six monomials in $Q$ gives
\begin{equation}\label{eq:diff}
 |J_1|\le C_{\nu,\kappa}\norm{(u,\theta)}_{H^2}\,\norm{\partial_2(u,\theta)}_{H^2}^2.
\end{equation}
This estimate holds for arbitrary $\nu,\kappa>0$.

\medskip
\noindent\textbf{Estimate of $J_2$.}
The pressure contribution is
\begin{align*}
J_2=&-\int\mathcal P(\partial_1\partial_2 p )\partial_1^2 u_2 \partial_1\partial_2 \theta\dd x+\int\mathcal P(\partial_2^2 p )\partial_1^2 u_2 \partial_1^2 \theta\dd x \\
 &-\int\Bigl(4\mathcal P(\partial_2 \theta)\partial_1^2 u_2
               -2\mathcal P(\partial_1 \theta)\partial_1\partial_2 u_2
               +\mathcal P(\partial_1 u_2)\partial_1\partial_2 \theta
               -\mathcal P(\partial_2 u_2)\partial_1^2 \theta \Bigr)\partial_1^2\partial_2 p\dd x \\
 &+2\int\mathcal P(\partial_1 \theta)\partial_1^2 u_2 \partial_1\partial_2^2 p\dd x\\*
 =:{}&J_{21}+J_{22}+J_{23}+J_{24}.
\end{align*}
Taking the divergence of the velocity equation gives
$\Delta p=\partial_2 \theta -\partial_i\partial_j(u_iu_j)$, with repeated indices summed over $1,2$. Decompose
\begin{equation}\label{eq:pressure-split}
 p=p_L+p_N,\qquad
 p_L=\Delta^{-1}\partial_2 \theta,\qquad
 p_N=-\Delta^{-1}\partial_i\partial_j(u_iu_j).
\end{equation}
For $j=1,\ldots,4$, write $J_{2j}=J_{2j,L}+J_{2j,N}$,
where $J_{2j,L}$ and $J_{2j,N}$ are obtained by replacing $p$
with $p_L$ and $p_N$, respectively.
Only pressure derivatives are used. The multiplier of $\partial_2 p_L$ is $\frac{\eta^2}{\xi^2+\eta^2}$, so
\begin{equation}\label{eq:linear-pressure}
\norm{\partial_2p_L}_{L^2}\le\norm\theta_{L^2},
\end{equation}
\begin{equation}\label{eq:linear-pressure-mixed}
\norm{\partial_1\partial_2p_L}_{L^2}\le\frac{1}{2}\norm{\partial_2\theta}_{L^2},
\end{equation}
\begin{equation}\label{eq:linear-pressure-second}
\norm{\partial_1^2\partial_2p_L}_{L^2}\le\frac{1}{2}\norm{\partial_1\partial_2\theta}_{L^2},
\end{equation}
\begin{equation}\label{eq:linear-pressure-H2}
\norm{\partial_1\partial_2p_L}_{H^2}\le C\norm{\partial_2\theta}_{H^2}.
\end{equation}
In particular, $\norm{\mathcal P(\partial_1\partial_2 p_L)}_{L^\infty}
\le C\norm{\partial_2 \theta}_{H^2}$.

For $J_{21,L}$, H\"older's inequality and \eqref{eq:linear-pressure-H2} give
\begin{align*}
 |J_{21,L}|=&\left|\int\mathcal P(\partial_1\partial_2 p_L )\partial_1^2 u_2 \partial_1\partial_2 \theta\dd x \right|\\
 \le&\norm{\mathcal P(\partial_1\partial_2 p_L )}_{L^\infty}
      \norm{\partial_1^2 u_2}_{L^2}\norm{\partial_1\partial_2 \theta}_{L^2}\\
 \le& C\norm{(u,\theta)}_{H^2}\norm{\partial_2(u,\theta)}_{H^2}^2.
\end{align*}
For $J_{22,L}$, we integrate by parts in $x_2$ and apply
\eqref{eq:triple} separately to the two resulting integrals.
In each application, the factor carrying $\partial_2$ is placed
in the undifferentiated $L^2$ position, while
$\mathcal P(\partial_2p_L)$ is differentiated in $x_1$.
Together with \eqref{eq:linear-pressure} and
\eqref{eq:linear-pressure-mixed}, this gives
\begin{align*}
 |J_{22,L}|
 =&\left|\int_{\R^2}
 \mathcal P(\partial_2^2p_L)
 \partial_1^2u_2\,\partial_1^2\theta\dd x\right|\\
 =&\left|\int_{\R^2}\mathcal P(\partial_2p_L)
 \Bigl(
 \partial_1^2\partial_2u_2\,\partial_1^2\theta
 +\partial_1^2u_2\,\partial_1^2\partial_2\theta
 \Bigr)\dd x\right|\\
 \le&C\bigl(
 \norm{\mathcal P(\partial_2p_L)}_{L^2}
 \norm{\mathcal P(\partial_1\partial_2p_L)}_{L^2}
 \bigr)^{\frac12}\\
 &\times\biggl(
 \norm{\partial_1^2\partial_2u_2}_{L^2}
 \bigl(
 \norm{\partial_1^2\theta}_{L^2}
 \norm{\partial_1^2\partial_2\theta}_{L^2}
 \bigr)^{\frac12}
 +\norm{\partial_1^2\partial_2\theta}_{L^2}
 \bigl(
 \norm{\partial_1^2u_2}_{L^2}
 \norm{\partial_1^2\partial_2u_2}_{L^2}
 \bigr)^{\frac12}
 \biggr)\\
 \le&C\norm{(u,\theta)}_{H^2}
       \norm{\partial_2(u,\theta)}_{H^2}^2.
\end{align*}
By the Sobolev embedding
$H^2(\R^2)\hookrightarrow L^\infty(\R^2)$,
the $H^2$ boundedness of $\mathcal P$, and
Lemma~\ref{lem:cutoff}, we have
\[
\norm{(\mathcal P(\partial_2 u_2),\mathcal P(\partial_2 \theta))}_{L^\infty}
    +\norm{(\partial_1\partial_2 u_2,\partial_1\partial_2 \theta)}_{L^2}
       \le C\norm{\partial_2(u,\theta)}_{H^2},
\]
and
\[
\norm{(\mathcal P(\partial_1 u_2),\mathcal P(\partial_1 \theta))}_{L^\infty}
       \le C\norm{(u,\theta)}_{H^2}.
\]
It follows that
\begin{align*}
 |J_{23,L}|=&\left|\int\Bigl(4\mathcal P(\partial_2 \theta)\partial_1^2 u_2
              -2\mathcal P(\partial_1 \theta)\partial_1\partial_2 u_2
              +\mathcal P(\partial_1 u_2)\partial_1\partial_2 \theta
              -\mathcal P(\partial_2 u_2)\partial_1^2 \theta \Bigr)\partial_1^2\partial_2 p_L\dd x \right|\\
 \le&\norm{\partial_1^2\partial_2 p_L}_{L^2}
       \Bigl(4\norm{\mathcal P(\partial_2 \theta)}_{L^\infty}\norm{\partial_1^2 u_2}_{L^2}
          +2\norm{\mathcal P(\partial_1 \theta)}_{L^\infty}\norm{\partial_1\partial_2 u_2}_{L^2}\\
 &+\norm{\mathcal P(\partial_1 u_2)}_{L^\infty}\norm{\partial_1\partial_2 \theta}_{L^2}
          +\norm{\mathcal P(\partial_2 u_2)}_{L^\infty}\norm{\partial_1^2 \theta}_{L^2}\Bigr)\\
 \le& C\norm{(u,\theta)}_{H^2}\norm{\partial_2(u,\theta)}_{H^2}^2.
\end{align*}
For $J_{24,L}$, integration by parts in $x_2$,
H\"older's inequality, Lemma~\ref{lem:cutoff}, and
\eqref{eq:linear-pressure-mixed} give
\begin{align*}
 |J_{24,L}|
 =&2\left|\int_{\R^2}
 \mathcal P(\partial_1\theta)\partial_1^2u_2
 \partial_1\partial_2^2p_L\dd x\right|\\
 =&2\left|\int_{\R^2}
 \Bigl(
 \mathcal P(\partial_1\partial_2\theta)\partial_1^2u_2
 +\mathcal P(\partial_1\theta)\partial_1^2\partial_2u_2
 \Bigr)\partial_1\partial_2p_L\dd x\right|\\
 \le&2\Bigl(
 \norm{\mathcal P(\partial_1\partial_2\theta)}_{L^\infty}
 \norm{\partial_1^2u_2}_{L^2}
 +\norm{\mathcal P(\partial_1\theta)}_{L^\infty}
 \norm{\partial_1^2\partial_2u_2}_{L^2}
 \Bigr)\norm{\partial_1\partial_2p_L}_{L^2}\\
 \le&C\norm{(u,\theta)}_{H^2}
       \norm{\partial_2(u,\theta)}_{H^2}^2.
\end{align*}
For the nonlinear pressure, the double Riesz transforms and the algebra property of $H^2(\R^2)$ yield
\begin{equation}\label{eq:nonlinear-pressure}
 \norm{\partial_2 p_N}_{H^2}
 \le C\norm{\partial_2 (u\otimes u)}_{H^2}
 \le C\norm u_{H^2}\norm{\partial_2 u}_{H^2}.
\end{equation}
For $J_{21,N}$ and $J_{23,N}$, we use
\[
 \norm{\mathcal P(\partial_1\partial_2 p_N)}_{L^\infty}
   +\norm{\partial_1^2\partial_2 p_N}_{L^2}
 \le C\norm u_{H^2}\norm{\partial_2 u}_{H^2}.
\]
Using these bounds in the estimates for $J_{21,L}$ and
$J_{23,L}$, with $p_L$ replaced by $p_N$, we obtain
\[
 |J_{21,N}|+|J_{23,N}|
 \le C\norm{(u,\theta)}_{H^2}^2
       \norm{\partial_2(u,\theta)}_{H^2}^2.
\]
For $J_{22,N}$ and $J_{24,N}$, we use the same integrations by parts as above, together with the bounds for $\partial_2p_N$ in $L^\infty$ and $\partial_1\partial_2p_N$ in $L^2$. In particular,
\begin{align*}
 |J_{22,N}|=&\left|\int\mathcal P(\partial_2 p_N)
            \Bigl(\partial_1^2\partial_2 u_2 \partial_1^2 \theta +\partial_1^2 u_2 \partial_1^2\partial_2 \theta \Bigr)\dd x\right|\\
 \le& C\norm{\partial_2 p_N}_{L^\infty}\,
                   \norm{(u,\theta)}_{H^2}\,\norm{\partial_2(u,\theta)}_{H^2}\\
 \le& C\norm{(u,\theta)}_{H^2}^2\,\norm{\partial_2(u,\theta)}_{H^2}^2.
\end{align*}
Similarly, integration by parts in $x_2$,
H\"older's inequality, Lemma~\ref{lem:cutoff}, and
\eqref{eq:nonlinear-pressure} give
\begin{align*}
 |J_{24,N}|
 =&2\left|\int_{\R^2}
 \mathcal P(\partial_1\theta)\partial_1^2u_2
 \partial_1\partial_2^2p_N\dd x\right|\\
 =&2\left|\int_{\R^2}
 \Bigl(
 \mathcal P(\partial_1\partial_2\theta)\partial_1^2u_2
 +\mathcal P(\partial_1\theta)\partial_1^2\partial_2u_2
 \Bigr)\partial_1\partial_2p_N\dd x\right|\\
 \le&2\Bigl(
 \norm{\mathcal P(\partial_1\partial_2\theta)}_{L^\infty}
 \norm{\partial_1^2u_2}_{L^2}
 +\norm{\mathcal P(\partial_1\theta)}_{L^\infty}
 \norm{\partial_1^2\partial_2u_2}_{L^2}
 \Bigr)\norm{\partial_1\partial_2p_N}_{L^2}\\
 \le&C\Bigl(
 \norm{\partial_2\theta}_{H^2}\norm{u}_{H^2}
 +\norm{\theta}_{H^2}\norm{\partial_2u}_{H^2}
 \Bigr)\norm{u}_{H^2}\norm{\partial_2u}_{H^2}\\
 \le&C\norm{(u,\theta)}_{H^2}^2
       \norm{\partial_2(u,\theta)}_{H^2}^2.
\end{align*}
Combining the linear and nonlinear contributions gives
\begin{equation}\label{eq:pressure-bound}
\begin{aligned}
 |J_2|\le&\sum_{j=1}^4\bigl(|J_{2j,L}|+|J_{2j,N}|\bigr)\\
 \le&C\Bigl(\norm{(u,\theta)}_{H^2}+\norm{(u,\theta)}_{H^2}^2\Bigr)\norm{\partial_2(u,\theta)}_{H^2}^2.
\end{aligned}
\end{equation}

\medskip
\noindent\textbf{Estimate of $J_3$.}
To estimate $J_3$, we further decompose it as
\begin{align*}
J_3=&\int[u\cdot\nabla,\mathcal P](\partial_1 u_2)\partial_1^2 u_2 \partial_1\partial_2 \theta\dd x-\int[u\cdot\nabla,\mathcal P](\partial_1 \theta)
                       \Bigl(2\partial_1^2 u_2 \partial_1\partial_2 u_2 +\partial_1^2 \theta \partial_1\partial_2 \theta \Bigr)\dd x\\
 &-\int[u\cdot\nabla,\mathcal P](\partial_2 u_2)\partial_1^2 u_2 \partial_1^2 \theta\dd x+\int[u\cdot\nabla,\mathcal P](\partial_2 \theta)
                       \Bigl(2(\partial_1^2 u_2)^2 +(\partial_1^2 \theta)^2 \Bigr)\dd x\\*
 =&:J_{31}+J_{32}+J_{33}+J_{34}.
\end{align*}
Since $\norm{\partial_2 u}_{L_{x_1}^\infty L_{x_2}^2}\le C\norm{\partial_2 u}_{H^2}$, Lemma~\ref{lem:commutator} gives
\begin{equation}\label{eq:Khor}
 \norm{([u\cdot\nabla,\mathcal P](\partial_1 u_2),[u\cdot\nabla,\mathcal P](\partial_1 \theta))}_{L_{x_2}^\infty L_{x_1}^2}
 \le C\norm{(u,\theta)}_{H^2}\,\norm{\partial_2(u,\theta)}_{H^2}.
\end{equation}
For $f=\partial_2 u_2,\partial_2 \theta$, the derivatives $\partial_1 f,\partial_2 f$ and their $x_1$ derivatives are bounded in $L^2$ by $\norm{\partial_2(u,\theta)}_{H^2}$. Thus \eqref{eq:mixed} and \eqref{eq:comm-infty} imply
\begin{equation}\label{eq:Kvert}
 \norm{([u\cdot\nabla,\mathcal P](\partial_2 u_2),[u\cdot\nabla,\mathcal P](\partial_2 \theta))}_{L^\infty}
 \le C\norm{\partial_2(u,\theta)}_{H^2}^2.
\end{equation}
For $J_{31}$, H\"older's inequality, \eqref{eq:mixed}, and \eqref{eq:Khor} give
\begin{align*}
 |J_{31}|\le&\int|[u\cdot\nabla,\mathcal P](\partial_1 u_2)\partial_1^2 u_2 \partial_1\partial_2 \theta |\dd x\\
 \le&\norm{[u\cdot\nabla,\mathcal P](\partial_1 u_2)}_{L_{x_2}^\infty L_{x_1}^2}
       \norm{\partial_1^2 u_2}_{L^2}\norm{\partial_1\partial_2 \theta}_{L_{x_2}^2L_{x_1}^\infty}\\
 \le& C\norm{[u\cdot\nabla,\mathcal P](\partial_1 u_2)}_{L_{x_2}^\infty L_{x_1}^2}
       \norm{\partial_1^2 u_2}_{L^2}
       \norm{\partial_1\partial_2 \theta}_{L^2}^{\frac{1}{2}}
       \norm{\partial_1^2\partial_2 \theta}_{L^2}^{\frac{1}{2}}\\
 \le& C\norm{(u,\theta)}_{H^2}^2\,\norm{\partial_2(u,\theta)}_{H^2}^2.
\end{align*}
Similarly,
\begin{align*}
 |J_{32}|=&\left|\int[u\cdot\nabla,\mathcal P](\partial_1\theta)
       \Bigl(2\partial_1^2u_2\partial_1\partial_2u_2
        +\partial_1^2\theta\partial_1\partial_2\theta\Bigr)\dd x\right|\\
 \le&\norm{[u\cdot\nabla,\mathcal P](\partial_1\theta)}_{L_{x_2}^\infty L_{x_1}^2}\Bigl(2\norm{\partial_1^2u_2}_{L^2}
                   \norm{\partial_1\partial_2u_2}_{L_{x_2}^2L_{x_1}^\infty}+\norm{\partial_1^2\theta}_{L^2}
                   \norm{\partial_1\partial_2\theta}_{L_{x_2}^2L_{x_1}^\infty}\Bigr)\\
 \le& C\norm{(u,\theta)}_{H^2}^2\norm{\partial_2(u,\theta)}_{H^2}^2.
\end{align*}
For $J_{33}$ and $J_{34}$, H\"older's inequality and \eqref{eq:Kvert} give
\begin{align*}
 |J_{33}|+|J_{34}|
 \le&\norm{[u\cdot\nabla,\mathcal P](\partial_2 u_2)}_{L^\infty}
           \norm{\partial_1^2 u_2}_{L^2}\norm{\partial_1^2 \theta}_{L^2}\\
 &+\norm{[u\cdot\nabla,\mathcal P](\partial_2 \theta)}_{L^\infty}
           \Bigl(2\norm{\partial_1^2 u_2}_{L^2}^2+\norm{\partial_1^2 \theta}_{L^2}^2\Bigr)\\
 \le& C\norm{(u,\theta)}_{H^2}^2\norm{\partial_2(u,\theta)}_{H^2}^2.
\end{align*}
Combining these estimates yields
\begin{equation}\label{eq:Kbound}
 |J_3|\le C\norm{(u,\theta)}_{H^2}^2\,\norm{\partial_2(u,\theta)}_{H^2}^2.
\end{equation}

\medskip
\noindent\textbf{Estimate of $J_4$.}
To estimate $J_4$, we further decompose it as
\begin{align*}
J_4=&-\int\mathcal P(\partial_2 u_2 \partial_1 \theta -\partial_1 u_2 \partial_2 \theta )
                  \Bigl(2\partial_1^2 u_2 \partial_1\partial_2 u_2 +\partial_1^2 \theta \partial_1\partial_2 \theta \Bigr)\dd x\\
 &+\int\mathcal P\Bigl((\partial_2 u_2)^2\Bigr)\partial_1^2 u_2 \partial_1^2 \theta\dd x-\int\mathcal P(\partial_2 u_2 \partial_2 \theta )
                  \Bigl(2(\partial_1^2 u_2)^2 +(\partial_1^2 \theta)^2 \Bigr)\dd x\\
 &+\int\Bigl(4\mathcal P(\partial_2 \theta)\partial_1^2 u_2
             -2\mathcal P(\partial_1 \theta)\partial_1\partial_2 u_2
             +\mathcal P(\partial_1 u_2)\partial_1\partial_2 \theta
             -\mathcal P(\partial_2 u_2)\partial_1^2 \theta \Bigr)\\
&\times\Bigl(\partial_2 u_2 \partial_1^2 u_2 -\partial_1 u_2 \partial_1\partial_2 u_2 \Bigr)\dd x+\int\Bigl(2\mathcal P(\partial_2 \theta)\partial_1^2 \theta
             -\mathcal P(\partial_1 \theta)\partial_1\partial_2 \theta
             -\mathcal P(\partial_2 u_2)\partial_1^2 u_2 \Bigr)\\
 &\times\Bigl(\partial_1\partial_2 u_2 \partial_1 \theta +2\partial_2 u_2 \partial_1^2 \theta
                         -2\partial_1 u_2 \partial_1\partial_2 \theta -\partial_2 \theta  \partial_1^2 u_2 \Bigr)\dd x\\
 &+2\int\mathcal P(\partial_1 \theta)\partial_1^2 u_2 \partial_2 u_2 \partial_1\partial_2 u_2\dd x+\int\Bigl(\mathcal P(\partial_1 \theta)\partial_1^2 \theta
                    -\mathcal P(\partial_1 u_2)\partial_1^2 u_2 \Bigr)\partial_1\partial_2 u_2 \partial_2 \theta\dd x\\*
 =&:J_{41}+J_{42}+J_{43}+J_{44}+J_{45}+J_{46}+J_{47}.
\end{align*}
Convolution in $x_2$ and \eqref{eq:mixed} give
\begin{equation}\label{eq:projected-products-mixed}
\bigl\|\mathcal P(
\partial_2u_2\partial_1\theta
-\partial_1u_2\partial_2\theta)\bigr\|_{L^\infty}
\le C\|(u,\theta)\|_{H^2}
      \|\partial_2(u,\theta)\|_{H^2}.
\end{equation}
Moreover,
\begin{equation}\label{eq:projected-products-square}
\bigl\|\mathcal P\Bigl((\partial_2u_2)^2\Bigr)\bigr\|_{L^\infty}
\le C\|\partial_2u_2\|_{H^2}^2,
\end{equation}
and
\begin{equation}\label{eq:projected-products-cross}
\bigl\|\mathcal P(\partial_2u_2\partial_2\theta)\bigr\|_{L^\infty}
\le C\|\partial_2u_2\|_{H^2}
      \|\partial_2\theta\|_{H^2}.
\end{equation}
To verify \eqref{eq:projected-products-mixed}, we estimate
\[
 \norm{\mathcal P(\partial_2 u_2 \partial_1 \theta )}_{L^\infty}
 \le C\norm{\partial_2 u_2}_{L^\infty}
          \norm{\partial_1 \theta}_{L_{x_1}^\infty L_{x_2}^2}
 \le C\norm{(u,\theta)}_{H^2}\,\norm{\partial_2(u,\theta)}_{H^2}.
\]
The term with $\partial_1 u_2 \partial_2 \theta$ is treated with $\partial_2 \theta$ in $L^\infty$. Estimates \eqref{eq:projected-products-square} and \eqref{eq:projected-products-cross} follow from the $L^1$ integrability of the convolution kernel and the embedding $H^2(\R^2)\hookrightarrow L^\infty(\R^2)$. H\"older's inequality then gives
\[
 |J_{41}|+|J_{42}|+|J_{43}|
 \le C\norm{(u,\theta)}_{H^2}^2\norm{\partial_2(u,\theta)}_{H^2}^2.
\]
Each product in $J_{44},\ldots,J_{47}$ contains a first derivative to which $\mathcal P$ has been applied, an untruncated first derivative, and two second derivatives. The factors $\mathcal P(\partial_2 u_2),\mathcal P(\partial_2 \theta)$ in $L^\infty$, and the mixed derivatives $\partial_1\partial_2 u_2,\partial_1\partial_2 \theta$ in $L^2$, can each be bounded both by $C\norm{(u,\theta)}_{H^2}$ and by $C\norm{\partial_2(u,\theta)}_{H^2}$. Also,
\begin{equation}\label{eq:factor-cutoff}
\norm{(\mathcal P(\partial_1 u_2),\mathcal P(\partial_1 \theta))}_{L^\infty}
       \le C\norm{(u,\theta)}_{H^2}.
\end{equation}
\begin{equation}\label{eq:factor-horizontal}
\norm{(\partial_1 u_2,\partial_1 \theta)}_{L^\infty}
       \le C\Bigl(\norm{(u,\theta)}_{H^2}+\norm{\partial_2(u,\theta)}_{H^2}\Bigr).
\end{equation}
\begin{equation}\label{eq:factor-vertical}
\norm{(\partial_2 u_2,\partial_2 \theta)}_{L^\infty}
       \le C\norm{\partial_2(u,\theta)}_{H^2}.
\end{equation}
When the untruncated first derivative is vertical,
\eqref{eq:factor-vertical} supplies one factor of the dissipation. A factor of the form $\mathcal P(\partial_2u_2)$ or $\mathcal P(\partial_2\theta)$, or a mixed second derivative, supplies the other. For example,
\begin{align*}
 \left|\int\mathcal P(\partial_2 u_2)\partial_2 u_2 \partial_1^2 u_2 \partial_1^2 \theta\dd x \right|
 \le&\norm{\mathcal P(\partial_2 u_2)}_{L^\infty}\norm{\partial_2 u_2}_{L^\infty}
       \norm{\partial_1^2 u_2}_{L^2}\norm{\partial_1^2 \theta}_{L^2}\\
 \le& C\norm{(u,\theta)}_{H^2}^2\norm{\partial_2(u,\theta)}_{H^2}^2.
\end{align*}
For a horizontal first derivative without a cutoff, we use the fact that each cutoff vertical coefficient and each mixed second derivative is bounded both by $C\norm{(u,\theta)}_{H^2}$ and by $C\norm{\partial_2(u,\theta)}_{H^2}$. Together with \eqref{eq:factor-horizontal}, this gives
\begin{align*}
 &\norm{(\partial_1 u_2,\partial_1 \theta)}_{L^\infty}
   \Bigl(\norm{(\mathcal P(\partial_2 u_2),\mathcal P(\partial_2 \theta))}_{L^\infty}
          +\norm{(\partial_1\partial_2 u_2,\partial_1\partial_2 \theta)}_{L^2}\Bigr)
 \le C\norm{(u,\theta)}_{H^2}\norm{\partial_2(u,\theta)}_{H^2}.
\end{align*}
Indeed, if the dissipation norm is no larger than the $H^2$ norm, use the former for the parenthesis and the latter for the horizontal first derivative. If the dissipation norm is larger, reverse these two choices. Each remaining product has a second factor with a vertical derivative, which is bounded by $\norm{\partial_2(u,\theta)}_{H^2}$. In particular, using \eqref{eq:factor-cutoff} as well,
\begin{align*}
\left|\int\mathcal P(\partial_2 \theta)\partial_1 u_2 \partial_1^2 u_2 \partial_1\partial_2 u_2\dd x \right|
 \le&\norm{\mathcal P(\partial_2 \theta)}_{L^\infty}\norm{\partial_1 u_2}_{L^\infty}
       \norm{\partial_1^2 u_2}_{L^2}\norm{\partial_1\partial_2 u_2}_{L^2}\\
 \le& C\norm{(u,\theta)}_{H^2}^2\norm{\partial_2(u,\theta)}_{H^2}^2,
\end{align*}
and
\begin{align*}
\left|\int\mathcal P(\partial_1 \theta)\partial_1 \theta \partial_1\partial_2 u_2 \partial_1\partial_2 \theta\dd x \right|
 \le&\norm{\mathcal P(\partial_1 \theta)}_{L^\infty}\norm{\partial_1 \theta}_{L^\infty}
       \norm{\partial_1\partial_2 u_2}_{L^2}\norm{\partial_1\partial_2 \theta}_{L^2}\\
 \le& C\norm{(u,\theta)}_{H^2}^2\norm{\partial_2(u,\theta)}_{H^2}^2.
\end{align*}
Applying these estimates to the products in $J_{44},\ldots,J_{47}$ gives
\[
 \sum_{j=4}^7|J_{4j}|\le C\norm{(u,\theta)}_{H^2}^2\norm{\partial_2(u,\theta)}_{H^2}^2.
\]
Consequently,
\begin{equation}\label{eq:ordinary-bound}
 |J_4|\le\sum_{j=1}^7|J_{4j}|\le C\norm{(u,\theta)}_{H^2}^2\,\norm{\partial_2(u,\theta)}_{H^2}^2.
\end{equation}

\noindent\textbf{Estimate of $J_5$.}
Integrating by parts in $x_2$, we obtain
\[
\begin{aligned}
J_5
={}&\int_{\mathbb R^2}
\Bigl(
\mathcal P(\partial_1\theta)\partial_1^2\theta
-\mathcal P(\partial_1u_2)\partial_1^2u_2
\Bigr)\partial_1u_2\,\partial_2^2\theta\,dx\\
={}&-\int_{\mathbb R^2}\partial_2\theta
\biggl(
\Bigl(
\mathcal P(\partial_1\partial_2\theta)\partial_1^2\theta
-\mathcal P(\partial_1\partial_2u_2)\partial_1^2u_2
\Bigr)\partial_1u_2+
\Bigl(
\mathcal P(\partial_1\theta)\partial_1^2\partial_2\theta
-\mathcal P(\partial_1u_2)\partial_1^2\partial_2u_2
\Bigr)\partial_1u_2\\
&+
\Bigl(
\mathcal P(\partial_1\theta)\partial_1^2\theta
-\mathcal P(\partial_1u_2)\partial_1^2u_2
\Bigr)\partial_1\partial_2u_2
\biggr)\,dx.
\end{aligned}
\]
By H\"older's inequality and Lemma~\ref{lem:cutoff}, we have
\begin{align*}
 |J_5|\le&C\norm{\partial_2 \theta}_{L^\infty}\Bigl(\norm{(\mathcal P(\partial_1\partial_2 \theta),\mathcal P(\partial_1\partial_2 u_2))}_{L^\infty}
       \norm{(\partial_1^2 u_2,\partial_1^2 \theta)}_{L^2}\norm{\partial_1 u_2}_{L^2}\\
 &+\norm{(\mathcal P(\partial_1 \theta),\mathcal P(\partial_1 u_2))}_{L^\infty}
       \norm{(\partial_1^2\partial_2 u_2,\partial_1^2\partial_2 \theta)}_{L^2}\norm{\partial_1 u_2}_{L^2}\\
 &+\norm{(\mathcal P(\partial_1 \theta),\mathcal P(\partial_1 u_2))}_{L^\infty}
       \norm{(\partial_1^2 u_2,\partial_1^2 \theta)}_{L^2}\norm{\partial_1\partial_2 u_2}_{L^2}\Bigr)\\
 \le& C\norm{(u,\theta)}_{H^2}^2\norm{\partial_2(u,\theta)}_{H^2}^2.
\end{align*}
Thus
\begin{equation}\label{eq:concentrated-bound}
 |J_5|\le C\norm{(u,\theta)}_{H^2}^2\,\norm{\partial_2(u,\theta)}_{H^2}^2.
\end{equation}

\medskip
\noindent\textbf{Estimate of $J_6$.}
The remaining terms involving $\partial_2u_1$ and $\partial_1\partial_2u_1$ are
\begin{align*}
J_6=&\int[\partial_2 u_1,\mathcal P](\partial_1 \theta)
                           \Bigl(2(\partial_1^2 u_2)^2 +(\partial_1^2 \theta)^2 \Bigr)\dd x-\int[\partial_2 u_1,\mathcal P](\partial_1 u_2) \,\partial_1^2 u_2 \partial_1^2 \theta\dd x \\
 &+\int \partial_1\partial_2 u_1 \Bigl(\mathcal P(\partial_1 \theta)\partial_1 \theta \partial_1^2 \theta
                -\mathcal P(\partial_1 u_2)\partial_1 \theta \partial_1^2 u_2 \Bigr)\dd x\\*
 =:{}&J_{61}+J_{62}+J_{63}.
\end{align*}

Indeed, the $\partial_2 u_1$ terms from the second-derivative equations contribute
\[
 \partial_2 u_1 \mathcal P(\partial_1 \theta)\Bigl(2(\partial_1^2 u_2)^2 +(\partial_1^2 \theta)^2 \Bigr)
       -\partial_2 u_1 \mathcal P(\partial_1 u_2)\partial_1^2 u_2 \partial_1^2 \theta,
\]
while the coefficient equations contribute
\[
 -\mathcal P(\partial_2 u_1 \partial_1 \theta )\Bigl(2(\partial_1^2 u_2)^2 +(\partial_1^2 \theta)^2 \Bigr)
       +\mathcal P(\partial_2 u_1 \partial_1 u_2 )\partial_1^2 u_2 \partial_1^2 \theta.
\]
Their sum gives $J_{61}+J_{62}$.

We use the identity
\begin{equation}\label{eq:r-comm}
 [\partial_2 u_1,\mathcal P](f)
    =\partial_2 ([u_1,\mathcal P](f))-[u_1,\mathcal P](\partial_2 f).
\end{equation}
For $f=\partial_1 u_2,\partial_1 \theta$, Lemma~\ref{lem:commutator} gives
\begin{equation}\label{eq:r-comm-bound}
\norm{[u_1,\mathcal P](f)}_{L^\infty}
        \le C\norm{(u,\theta)}_{H^2}\,\norm{\partial_2(u,\theta)}_{H^2},
\end{equation}
and
\begin{equation}\label{eq:r-comm-derivative-bound}
\norm{[u_1,\mathcal P](\partial_2 f)}_{L^\infty}
        \le C\norm{\partial_2(u,\theta)}_{H^2}^2.
\end{equation}
Substitution of \eqref{eq:r-comm} and integration by parts yield
\begin{align*}
 J_{61}=&\int[\partial_2 u_1,\mathcal P](\partial_1 \theta) \Bigl(2(\partial_1^2 u_2)^2 +(\partial_1^2 \theta)^2 \Bigr)\dd x\\*
 =&-\int[u_1,\mathcal P](\partial_1 \theta)
                \Bigl(4\partial_1^2 u_2 \partial_1^2\partial_2 u_2 +2\partial_1^2 \theta \partial_1^2\partial_2 \theta \Bigr)\dd x
 \\ &-\int[u_1,\mathcal P](\partial_1\partial_2 \theta)
                \Bigl(2(\partial_1^2 u_2)^2 +(\partial_1^2 \theta)^2 \Bigr)\dd x,\\
 J_{62}=&-\int[\partial_2 u_1,\mathcal P](\partial_1 u_2) \,\partial_1^2 u_2 \partial_1^2 \theta\dd x \\*
 =&\int[u_1,\mathcal P](\partial_1 u_2)
                \Bigl(\partial_1^2\partial_2 u_2 \partial_1^2 \theta +\partial_1^2 u_2 \partial_1^2\partial_2 \theta \Bigr)\dd x
 \\ &+\int[u_1,\mathcal P](\partial_1\partial_2 u_2) \,\partial_1^2 u_2 \partial_1^2 \theta\dd x .
\end{align*}
The $L^1$ norms of the differentiated products are bounded by
$C\norm{(u,\theta)}_{H^2}\norm{\partial_2(u,\theta)}_{H^2}$, while the undifferentiated products are bounded by $C\norm{(u,\theta)}_{H^2}^2$. Estimates \eqref{eq:r-comm-bound} and \eqref{eq:r-comm-derivative-bound}, together with H\"older's inequality, yield
\[
 |J_{61}|+|J_{62}|\le C\norm{(u,\theta)}_{H^2}^2\norm{\partial_2(u,\theta)}_{H^2}^2.
\]

For $J_{63}$, use $\partial_1\partial_2 u_1 =-\partial_2^2 u_2$ and integrate once in $x_2$. This gives
\begin{align*}
 J_{63}=&\int \partial_1\partial_2 u_1 \Bigl(\mathcal P(\partial_1 \theta)\partial_1 \theta \partial_1^2 \theta
                -\mathcal P(\partial_1 u_2)\partial_1 \theta \partial_1^2 u_2 \Bigr)\dd x\\
 =&\int \partial_2 u_2 \Bigl(
       \mathcal P(\partial_1\partial_2 \theta)\partial_1 \theta \partial_1^2 \theta
      +\mathcal P(\partial_1 \theta)\partial_1\partial_2 \theta \partial_1^2 \theta
      +\mathcal P(\partial_1 \theta)\partial_1 \theta \partial_1^2\partial_2 \theta \\
 &-\mathcal P(\partial_1\partial_2 u_2)\partial_1 \theta \partial_1^2 u_2
      -\mathcal P(\partial_1 u_2)\partial_1\partial_2 \theta \partial_1^2 u_2
      -\mathcal P(\partial_1 u_2)\partial_1 \theta \partial_1^2\partial_2 u_2 \Bigr)\dd x.
\end{align*}
By H\"older's inequality, we place $\partial_2u_2$ and the factor to which $\mathcal P$ has been applied in $L^\infty$ and the other two factors in $L^2$. The vertical derivative introduced by integration by parts provides the second factor controlled by $\norm{\partial_2(u,\theta)}_{H^2}$. For example,
\begin{align*}
 \left|\int \partial_2 u_2 \mathcal P(\partial_1 \theta)\partial_1 \theta \partial_1^2\partial_2 \theta\dd x \right|
 \le&\norm{\partial_2 u_2}_{L^\infty}\norm{\mathcal P(\partial_1 \theta)}_{L^\infty}
       \norm{\partial_1 \theta}_{L^2}\norm{\partial_1^2\partial_2 \theta}_{L^2}\\
 \le& C\norm{(u,\theta)}_{H^2}^2\norm{\partial_2(u,\theta)}_{H^2}^2.
\end{align*}
The same estimates apply to the other five terms, so
\[
 |J_{63}|\le C\norm{(u,\theta)}_{H^2}^2\norm{\partial_2(u,\theta)}_{H^2}^2.
\]
Therefore,
\begin{equation}\label{eq:r-bound}
 |J_6|\le\sum_{j=1}^3|J_{6j}|\le C\norm{(u,\theta)}_{H^2}^2\,\norm{\partial_2(u,\theta)}_{H^2}^2.
\end{equation}
Combining \eqref{eq:diff}, \eqref{eq:pressure-bound}, \eqref{eq:Kbound}, \eqref{eq:ordinary-bound}, \eqref{eq:concentrated-bound}, and \eqref{eq:r-bound} in \eqref{eq:Qsix} proves \eqref{eq:Qprime}.
\end{proof}

\medskip
Integrating \eqref{eq:Qprime} in time gives
\begin{align*}
 \sup_{0\le\tau\le t}
 \left|\int_0^\tau\sum_{j=1}^6J_j\dd s\right|
 \le& C_{\nu,\kappa}
 \int_0^t\left(\norm{(u,\theta)}_{H^2}
                  +\norm{(u,\theta)}_{H^2}^2\right)
                  \norm{\partial_2(u,\theta)}_{H^2}^2\dd s\\
 \le& C_{\nu,\kappa}\bigl(E(t)^{\frac{3}{2}}+E(t)^2\bigr).
\end{align*}
Combining this bound with \eqref{eq:closure} and the endpoint estimate yields
\begin{equation}\label{eq:N-time-bound}
 \sup_{0\le\tau\le t}\left|\int_0^\tau (I_{14,\mathcal P}+I_{22,\mathcal P})(s)\dd s\right|
 \le C_{\nu,\kappa}\bigl(E(t)^{\frac{3}{2}}+E(t)^2\bigr).
\end{equation}
Substituting this estimate into \eqref{eq:energy-time-reduction}
yields
\begin{equation}\label{eq:bootstrap}
 E(t)\le C_0E(0)+C_1\bigl(E(t)^{\frac{3}{2}}+E(t)^2\bigr),
\end{equation}
where $C_0,C_1\ge1$ depend only on $\nu$, $\kappa$, and the
fixed cutoff function $\chi$.

To close \eqref{eq:bootstrap}, choose $\varepsilon_0>0$ such that
\[
4C_0\varepsilon_0^2\le1,
\]
and
\[
4C_1\sqrt{C_0}\,\varepsilon_0\le\frac{1}{2}.
\]
Assume $E(0)^{\frac{1}{2}}\le\varepsilon_0$. If $E(0)>0$, continuity
gives $E(t)\le4C_0E(0)$ on a short time interval.
As long as this bound holds, $E(t)\le1$ and
$E(t)^2\le E(t)^{\frac{3}{2}}$. Hence \eqref{eq:bootstrap} gives
\begin{align*}
 E(t)\le& C_0E(0)+2C_1E(t)^{\frac{3}{2}}\\
     \le& C_0E(0)+4C_1\sqrt{C_0}\,E(0)^{\frac{1}{2}}E(t)\\
     \le& C_0E(0)+\frac{1}{2}E(t).
\end{align*}
Consequently,
\begin{equation}\label{eq:closed-energy}
 E(t)\le2C_0E(0).
\end{equation}
Since $E(t)$ is continuous for smooth solutions, this improvement
extends \eqref{eq:closed-energy} throughout the interval of smooth
existence. If $E(0)=0$, \eqref{eq:L2} gives the zero solution.
By the definition of $E(t)$, we have proved
\begin{equation}\label{eq:uniform-bound}
 \sup_{0\le s\le t}\norm{(u,\theta)(s)}_{H^2}^2
 +\int_0^t\norm{\partial_2(u,\theta)(s)}_{H^2}^2\dd s
 \le C_*\norm{(u_0,\theta_0)}_{H^2}^2,
\end{equation}
with $C_*$ independent of $t$ and of the approximation index.

We return to $(u^{(n)},\theta^{(n)})$. By \eqref{eq:initial-approximation}, the initial smallness required above holds uniformly in $n$. On every finite interval $[0,T]$ within the interval of smooth existence, Lemma~\ref{lem:cutoff} and \eqref{eq:uniform-bound} give
\begin{equation}\label{eq:continuation}
\begin{aligned}
 \int_0^T\norm{\nabla(u^{(n)},\theta^{(n)})}_{L^\infty}\dd t
 \le& CT\sup_{0\le t\le T}\norm{(u^{(n)},\theta^{(n)})(t)}_{H^2}+C\sqrt T\left(\int_0^T
           \norm{(\partial_2 u ^{(n)},\partial_2 \theta ^{(n)})}_{H^2}^2\dd t\right)^{\frac{1}{2}}\\
 \le& C_{\nu,\kappa}\varepsilon_0(T+\sqrt T).
\end{aligned}
\end{equation}
Gronwall's inequality applied to \eqref{eq:high-energy} yields
\[
 \norm{(u^{(n)},\theta^{(n)})(t)}_{H^m}^2
 \le\norm{(u_0^{(n)},\theta_0^{(n)})}_{H^m}^2
       \exp\!\left(C_m\int_0^t
           \norm{\nabla(u^{(n)},\theta^{(n)})}_{L^\infty}\dd s\right).
\]
The continuation criterion \eqref{eq:local-continuation}
therefore extends each $(u^{(n)},\theta^{(n)})$ globally,
and \eqref{eq:uniform-bound} holds for all $t\ge0$
uniformly in $n$.

\subsection{Passage to the limit and strong time continuity}
\label{sec:existence}

Fix $T>0$. Taking the $L^2$ inner products of the
difference equations with $u^{(n)}-u^{(k)}$ and
$\theta^{(n)}-\theta^{(k)}$, respectively, and using
incompressibility and cancellation of the coupling terms,
we obtain
\begin{align}
 &\frac{1}{2}\frac{\mathrm d}{\mathrm dt}
       \norm{(u^{(n)}-u^{(k)},\theta^{(n)}-\theta^{(k)})}_{L^2}^2
       +\nu\norm{\partial_2 (u^{(n)}-u^{(k)})}_{L^2}^2
       +\kappa\norm{\partial_2 (\theta^{(n)}-\theta^{(k)})}_{L^2}^2\notag\\
 =&-\int\bigl((u^{(n)}-u^{(k)})\cdot\nabla u^{(k)}\bigr)
                         \cdot(u^{(n)}-u^{(k)})\dd x-\int\bigl((u^{(n)}-u^{(k)})\cdot\nabla\theta^{(k)}\bigr)
                         (\theta^{(n)}-\theta^{(k)})\dd x\notag\\
 \le&\norm{\nabla u^{(k)}}_{L^\infty}\norm{u^{(n)}-u^{(k)}}_{L^2}^2
      +\norm{\nabla\theta^{(k)}}_{L^\infty}
          \norm{u^{(n)}-u^{(k)}}_{L^2}\norm{\theta^{(n)}-\theta^{(k)}}_{L^2}\notag\\
 \le& C\norm{\nabla(u^{(k)},\theta^{(k)})}_{L^\infty}
             \norm{(u^{(n)}-u^{(k)},\theta^{(n)}-\theta^{(k)})}_{L^2}^2.
 \label{eq:difference}
\end{align}
By \eqref{eq:continuation} and Gronwall's inequality,
\begin{align*}
 &\sup_{0\le t\le T}
      \norm{(u^{(n)}-u^{(k)},\theta^{(n)}-\theta^{(k)})(t)}_{L^2}^2+\int_0^T\Bigl(
      \nu\norm{\partial_2 (u^{(n)}-u^{(k)})}_{L^2}^2
      +\kappa\norm{\partial_2 (\theta^{(n)}-\theta^{(k)})}_{L^2}^2\Bigr)\dd t\\
 \le& C_T
       \norm{(u_0^{(n)}-u_0^{(k)},\theta_0^{(n)}-\theta_0^{(k)})}_{L^2}^2,
\end{align*}
where $C_T$ is independent of $n$ and $k$.
By \eqref{eq:initial-convergence},
$(u^{(n)},\theta^{(n)})$ is a Cauchy sequence
in $C([0,T];L^2)$.
Denote its limit by $(u,\theta)$.
Interpolation with \eqref{eq:uniform-bound} yields
\[
(u^{(n)},\theta^{(n)})\longrightarrow(u,\theta)
\quad\text{in }C([0,T];H^s),
\qquad 0\le s<2.
\]
Moreover, after passing to a subsequence,
\[
\begin{aligned}
(u^{(n)},\theta^{(n)})
&\stackrel{*}{\rightharpoonup}(u,\theta)
&&\text{in }L^\infty(0,T;H^2),\\
\partial_2(u^{(n)},\theta^{(n)})
&\rightharpoonup\partial_2(u,\theta)
&&\text{in }L^2(0,T;H^2).
\end{aligned}
\]
For $1<s<2$, the embedding
$H^s(\mathbb R^2)\hookrightarrow L^\infty(\mathbb R^2)$
gives convergence of the transport terms in
$C([0,T];L^2)$.
Passing to the limit in the equations and recovering
the pressure from \eqref{eq:pressure-split}, we obtain
a solution of \eqref{eq:system} with initial data
$(u_0,\theta_0)$.
By weak lower semicontinuity,
\begin{equation}\label{eq:limit-bound}
 \mathop{\rm ess\,sup}_{0\le t\le T}
 \norm{(u,\theta)(t)}_{H^2}^2
 +\int_0^T
 \norm{\partial_2(u,\theta)(t)}_{H^2}^2\,dt
 \le C_*\norm{(u_0,\theta_0)}_{H^2}^2.
\end{equation}
The limits agree on overlapping time intervals,
and $C_*$ is independent of $T$.
Thus the solution is global, and letting $T\to\infty$
gives the bound on the total dissipation.

To prove strong continuity in $H^2$, we first note that
the equations, the Sobolev product estimates, and
\eqref{eq:pressure-split} give
\[
\begin{aligned}
\norm{(\partial_tu,\partial_t\theta)}_{H^1}
\le C_{\nu,\kappa}\bigl(
&\norm{(u,\theta)}_{H^2}
+\norm{(u,\theta)}_{H^2}^2+\norm{\partial_2(u,\theta)}_{H^2}
\bigr).
\end{aligned}
\]
Hence, by \eqref{eq:limit-bound},
\[
(\partial_tu,\partial_t\theta)\in L^2(0,T;H^1).
\]
It follows that $(u,\theta)\in C([0,T];H^1)$.
Together with the uniform $H^2$ bound, this implies
weak continuity in $H^2$.

To obtain continuity of the $H^2$ norm, we justify the original energy identity for the limit. For $|\alpha|=2$ and a component $f$ of $(u,\theta)$, the product rule gives
\begin{equation}\label{eq:H2-commutator}
 \norm{[\partial^\alpha,u\cdot\nabla]f}_{L^2}
 \le C\Bigl(\norm{\nabla u}_{L^\infty}\norm f_{H^2}
            +\norm u_{H^2}\norm{\nabla f}_{L^\infty}\Bigr).
\end{equation}
One derivative on $u$ is placed in $L^\infty$, while two derivatives on $u$ are paired with $\nabla f$ in $L^\infty$. By \eqref{eq:lipschitz} and \eqref{eq:limit-bound}, the right-hand side is integrable in time. In particular,
\begin{align*}
 &\left|\int_{\R^2}[\partial_1^2,u\cdot\nabla]u_1\,\partial_1^2 u_1\dd x\right|
   +\left|\int_{\R^2}[\partial_2^2,u\cdot\nabla]u_1\,\partial_2^2 u_1\dd x\right|\\*
 &+\left|\int_{\R^2}[\partial_1^2,u\cdot\nabla]u_2\,\partial_1^2 u_2\dd x\right|
   +\left|\int_{\R^2}[\partial_2^2,u\cdot\nabla]u_2\,\partial_2^2 u_2\dd x\right|\\*
 &+\left|\int_{\R^2}[\partial_1^2,u\cdot\nabla]\theta\,\partial_1^2 \theta\dd x\right|
   +\left|\int_{\R^2}[\partial_2^2,u\cdot\nabla]\theta\,\partial_2^2 \theta\dd x\right|\\*
 \le& C\norm{(u,\theta)}_{H^2}^2
       \Bigl(\norm{(u,\theta)}_{H^2}
                   +\norm{\partial_2(u,\theta)}_{H^2}\Bigr)
       \in L^1(0,T).
\end{align*}

Let $\rho\in C_c^\infty(\mathbb R^2)$ be nonnegative and even,
with $\int_{\mathbb R^2}\rho(x)\,dx=1$. For $\varepsilon>0$, define
\[
\rho_\varepsilon(x)=\varepsilon^{-2}\rho(\frac{x}{\varepsilon}),
\qquad
J_\varepsilon f=\rho_\varepsilon*f.
\]
For $i=1,2$, we apply $J_\epsilon\partial_i^2$
to the velocity and temperature equations in
\eqref{eq:system}, test against
$J_\epsilon\partial_i^2u$ and
$J_\epsilon\partial_i^2\theta$, respectively,
and sum over $i$.
The previously established regularity
$\partial_t(u,\theta)\in L^2(0,T;H^1)$
justifies this calculation for each fixed $\epsilon>0$.

For $i=1,2$, the commutator estimate
\[
\|[J_\epsilon,u\cdot\nabla]\partial_i^2(u,\theta)\|_{L^2}
\le C\|\nabla u\|_{L^\infty}
     \|\partial_i^2(u,\theta)\|_{L^2}
\]
holds uniformly in $\epsilon$.
Since $\nabla u\in L^1(0,T;L^\infty)$ and
$(u,\theta)\in L^\infty(0,T;H^2)$,
a density argument and dominated convergence give
\[
[J_\epsilon,u\cdot\nabla]\partial_i^2(u,\theta)
\longrightarrow0
\quad\text{in }L^1(0,T;L^2).
\]
The remaining nonlinear terms pass to the limit by
\eqref{eq:H2-commutator} and dominated convergence.

For the diffusion terms, we integrate by parts in $x_2$
and use
\[
J_\epsilon\partial_2\partial_i^2(u,\theta)
\longrightarrow\partial_2\partial_i^2(u,\theta)
\quad\text{in }L^2(0,T;L^2),
\qquad i=1,2,
\]
which follows from \eqref{eq:limit-bound}.
The pressure terms vanish by incompressibility,
and the coupling terms cancel between the velocity
and temperature equations.
Letting $\epsilon\to0$, we obtain the time-integrated
form of \eqref{eq:base} for every $t\in[0,T]$.
The same argument without differentiation gives
\eqref{eq:L2}.

These identities and the preceding integrability
estimates imply that
\[
t\longmapsto
\|(u,\theta)(t)\|_{L^2}^2
+\sum_{i=1}^2
\|\partial_i^2(u,\theta)(t)\|_{L^2}^2
\]
is continuous on $[0,T]$.
By \eqref{eq:equivalence}, this is the square of
an equivalent Hilbert norm on $H^2$.
Together with weak continuity in $H^2$, this yields
\[
(u,\theta)\in C([0,T];H^2).
\]
Since $T>0$ is arbitrary, the asserted regularity
and estimate in Theorem~\ref{thm:main} follow.

\subsection{Uniqueness}\label{sec:uniqueness}

Let $(u^{(1)},\theta^{(1)})$ and $(u^{(2)},\theta^{(2)})$ be two solutions in the stated class with the same initial data. By \eqref{eq:lipschitz},
\begin{align*}
& \int_0^T\norm{\nabla(u^{(2)},\theta^{(2)})}_{L^\infty}\dd t\\
 \le& CT\norm{(u^{(2)},\theta^{(2)})}_{L^\infty(0,T;H^2)}
   +C\sqrt T\norm{(\partial_2 u ^{(2)},\partial_2 \theta ^{(2)})}_{L^2(0,T;H^2)}<\infty.
\end{align*}
The same subtraction and testing used in \eqref{eq:difference} are justified for these solutions by spatial mollification. After dropping the nonnegative dissipation, Gronwall's inequality gives
\begin{align*}
 &\norm{(u^{(1)}-u^{(2)},\theta^{(1)}-\theta^{(2)})(t)}_{L^2}^2\\
 \le&\norm{(u^{(1)}-u^{(2)},\theta^{(1)}-\theta^{(2)})(0)}_{L^2}^2
       \exp\!\left(C\int_0^t
            \norm{\nabla(u^{(2)},\theta^{(2)})}_{L^\infty}\dd s\right)=0.
\end{align*}
The two solutions coincide on every finite interval. This proves uniqueness and completes the proof of Theorem~\ref{thm:main}.

{\bf Acknowledgements}
This work is supported by National Natural Science Foundation of China under Grants 12125102, 12526202, 12671245, 12631009.

{\bf Declarations}

{\bf Conflict of interest} The authors declare no conflict of interests.

{\bf Data availability} No data was used in this research.

{\bf AI declaration} OpenAI's GPT was used to assist with language editing, consistency checking, and the organization of the manuscript. The authors are responsible for the mathematical content and conclusions of the article.

\begingroup
\linespread{1}\selectfont

\endgroup
\end{document}